\pdfoutput=1
\documentclass{amsart}
\usepackage{graphicx}

\usepackage{array}
\usepackage{cite}
\usepackage{url}
\usepackage[hidelinks]{hyperref}
\usepackage[margin=1in]{geometry}

\usepackage{xcolor}
\usepackage{graphicx}

\definecolor{plotblue}{HTML}{1F77B4}
\definecolor{plotorange}{HTML}{FF7F0E}
\definecolor{plotgreen}{HTML}{2CA02C}
\definecolor{plotred}{HTML}{D62728}
\definecolor{plotpurple}{HTML}{9467BD}

\usepackage{float}

\usepackage{amsfonts}
\usepackage{amsmath}
\usepackage{array}
\usepackage{blkarray}
\usepackage{framed}
\usepackage{amsthm}
\usepackage{etoolbox}
\usepackage{enumitem}
\newtheorem{remark}{Remark}
\newtheorem{theorem}{Theorem}
\newtheorem{prop}{Proposition}

\def\R{{\mathbb R}}

\newcommand{\vol}{\operatorname{vol}}
\newcommand{\Vol}{\operatorname{Vol}}

\usepackage[normalem]{ulem}

\usepackage[ruled]{algorithm}
\usepackage[noend]{algpseudocode}

\usepackage{algorithm}
\usepackage{algpseudocode}
\algtext*{EndFor}\algtext*{EndProcedure}

\title[Geodesic shooting for intrinsic Sobolev metrics]{Numerical integration of geodesic shooting equations for invariant Sobolev metrics on curve and surface spaces}
\author[Samundra Regmi]{Samundra Regmi\textsuperscript{1}}
\author[Emmanuel Hartman]{Emmanuel Hartman\textsuperscript{1}}
\author[Andreas Mang]{Andreas Mang\textsuperscript{1,2}}
\author[Nicolas Charon]{Nicolas Charon\textsuperscript{1}}
\makeatletter
\patchcmd{\@setauthors}{\@topsep30\p@}{\@topsep20\p@}{}{}
\patchcmd{\@setauthors}{\endtrivlist}{\par
  {\normalfont\footnotesize\itshape
  \textsuperscript{1}Department of Mathematics, University of Houston, Houston, TX, USA\par
  \textsuperscript{2}Department of Mathematics, Tufts University, Medford, MA, USA\par
  Email addresses: sregmi5@uh.edu, ehartma2@cougarnet.uh.edu, andreas.mang@tufts.edu, ncharon@central.uh.edu\par}%
  \vspace{-6pt}\endtrivlist}{}{}
\makeatother
\date{\today}

\begin{document}

\begin{abstract}
In this work, we address the issue of numerically computing geodesics in the shape space of parametrized curves and surfaces when equipped with an invariant Sobolev metric. This family of Riemannian metrics has a long standing history, notably in the field of shape analysis, and has played an important role in multiple applications to areas such as computer vision, computational anatomy or shape optimization. Despite significant advances on the mathematical study of these metrics' properties and of their corresponding geodesics, there has been comparatively less work on numerical aspects. Most of the proposed approaches for integrating the initial value problem associated to the geodesic equations have been derived from the principles of discrete geodesic calculus. They typically require solving high-dimensional nonlinear systems of equations at each time step, which can become computationally expensive and possibly unstable in high sampling regimes. While parametric representations (Fourier, splines, $\ldots$) have been considered to alleviate this issue, it limits generality and flexibility. The approach we propose instead directly operates over curve or surface meshes, by relying on the discrete Hamiltonian geodesic equations, whose solutions can then be obtained via adequate time integrators. Beyond solving the initial value problem, we derive a geodesic shooting scheme for the boundary value problem. We also illustrate how these methods can further be used to approximate parallel transport in shape spaces. Extensive numerical experiments on curve and surface data are provided as empirical validation for each of the proposed schemes.
\end{abstract}

\maketitle

\section{Introduction}
The field of shape analysis (or geometric data science) is concerned with the long standing problem of building quantitative statistical models and methods for datasets made of geometric objects, including, for instance, curves, surfaces or point clouds$\ldots$ Among the various proposed approaches that have come out from this research area over the past three decades, one of the prevalent directions has been arguably that of the Riemannian shape space framework initiated by works such as \cite{grenander1996elements,younes1998computable,miller2002metrics,michor2006riemannian}. Indeed, a wide range of tasks, from the registration and interpolation of shapes to the estimation of means, principal modes of variations or regression models from shape cohorts, can be naturally framed in the Riemannian metric setting. Thus, the quest of building such (generally infinite-dimensional) Riemannian structures on shape spaces has focused a lot of effort in this field and been the source of many important contributions.

When shapes are represented as smooth parametrized curves or surfaces, i.e.\ as
immersions of $S^1$ or of a two-dimensional manifold into the Euclidean space $\mathbb{R}^d$, a natural requirement is that the metric be invariant under reparametrizations,
and possibly rigid motions, so that it induces a metric on the quotient space of
unparametrized shapes. Perhaps the simplest of those is the invariant $L^2$ metric on parameter space. However, as was shown in the seminal work of~\cite{michor2006riemannian}, it turns out to have a completely vanishing geodesic distance. This motivated the exploration of the more general elastic \cite{younes1998computable,srivastava2010shape} and intrinsic Sobolev metric \cite{michor2007overview,Bauer2011} frameworks as a convenient way to build entire families of reparametrization-invariant metrics on Euclidean curves and surfaces, and even more generally for manifold-valued curves \cite{bauer2020sobolev} as well as shape graphs and spatial networks \cite{guo2022statistical,sukurdeep2022new}. The class of Sobolev metrics, in particular, is defined via arc length or surface derivatives and integrals, and is a very natural extension of the invariant $L^2$ metric. Their mathematical properties are by now well understood in the case of Euclidean curves. The geodesic distance is non-degenerate for metrics of order one and higher with the geodesic equation being locally well posed \cite{michor2007overview}. Furthermore, it is globally well posed and the space of immersed curves is both geodesically and metrically complete for metrics of order two or higher \cite{bruveris2014geodesic}. On the space of surfaces, however, while the same non-degeneracy result still holds, geodesic and metric completeness remain much more evasive: the only exception being the very recent work of \cite{bauer2025completeness} that shows completeness for a family of curvature-weighted third-order Sobolev metrics.

Finding the geodesic between two given shapes (the \textit{boundary value problem} or \textit{logarithm map}) and extrapolating a geodesic from an initial point and velocity (the \textit{initial value problem} or \textit{exponential map}) are two of the fundamental problems of Riemannian shape analysis as they underpin any more advanced task such as Fr\'{e}chet mean estimation, geodesic regression, parallel transport$\ldots$ Even if globally well-posed, the geodesic equations associated to invariant Sobolev metrics typically lead to high-order nonlinear evolution PDEs for which there are no explicit solutions outside of very particular configurations \cite{Bauer2011}, and thus both log and exponential maps must be computed numerically in practice. Yet, in contrast to the aforementioned theoretical works, the discrete and numerical aspects of geodesic estimation for Sobolev metrics have received comparatively less attention in the literature. The boundary value problem (BVP) is usually handled by minimizing a discretized path energy~\cite{nardi2016geodesics,bauer2017numerical},
with curves or surfaces represented, e.g., by
B-splines~\cite{bauer2017numerical}, Fourier coefficients \cite{beutler2025discrete}, spherical harmonics~\cite{Su2020}, or triangular meshes~\cite{Hartman2023}. For the initial value problem (IVP), existing approaches are almost exclusively based on the principles
of discrete geodesic calculus~\cite{RumpfWirth2015}, in which the solution is built sequentially at each time point by enforcing geodesic midpoint relationships along the discrete trajectory. In the case of shapes, each time step then involves solving a nonlinear system whose size is proportional to the number of vertices or the dimension of the parametric representation of the underlying shape \cite{bauer2017numerical,Hartman2023,beutler2025discrete}. With finely sampled curves or surfaces, this process can become computationally expensive, and the convergence of the inner nonlinear solver may deteriorate.

In the present paper, we propose an alternative approach for numerically solving the geodesic IVP and BVP associated to Sobolev metrics of any order on curve or surface meshes. It can be seen as a discretize-then-optimize scheme in which we leverage the Hamiltonian form of the geodesic equations. Using proper discretized versions of differential operators along curves and surfaces, these Hamiltonian equations turn into a high-dimensional coupled systems of nonlinear ODEs. In this formulation, the IVP can then be tackled efficiently through usual high-order explicit or implicit numerical integrators, which we select by conducting a careful empirical evaluation and performance comparison. For the BVP, instead of the path straightening schemes described above, we derive a multi-step \textit{shooting algorithm} based on our IVP solver. To our knowledge, this is the first proposed geodesic shooting strategy in the context of the Sobolev shape metric framework. Our specific contributions in this work are thus the following:
\begin{itemize}
    \item We introduce a flexible and unified numerical pipeline for computing the logarithm and exponential maps on both the spaces of curves and surfaces. Our approach operates directly on discrete meshes without the need for parametric representations making it therefore easily adaptable to different variants of Sobolev metrics (such as the class of scale-invariant ones) as well as curves and surfaces of various topologies.
    \item We derive several asymptotic convergence results that establish the consistency of our proposed discretized Sobolev energies with their continuous analogue under mesh refinement.
    \item We provide extensive empirical validation of our proposed IVP and BVP schemes first by comparing the obtained numerical solutions directly with the ground truth expressions when these are known and second, for randomized generic sets of examples, by tracking the preservation of quantities such as energy and momenta along the estimated geodesics. We compare, in terms of numerical errors and computational efficiency, our IVP integrator with the discrete geodesic calculus schemes of \cite{Hartman2023,beutler2025discrete} and our geodesic shooting approach for the BVP with previous path-straightening methods.
    \item We illustrate how these schemes can be used, beyond the computations of geodesics, to approximate parallel transport in shape spaces via ladder methods. We specifically implement the Schild's ladder and pole ladder algorithms and compare their performance on this task.
\end{itemize}
The rest of the paper is organized as follows. Section \ref{sec:background} introduces the mathematical background on the framework of invariant Sobolev metrics on shape spaces with a particular focus on the properties of the corresponding geodesic equations. In section \ref{sec:discretization}, we present our discrete setting for the metrics and Hamiltonian equations. Section \ref{sec:numerical_approach} describes the proposed numerical approaches for the IVP, BVP and their use in ladder schemes for parallel transport approximation. Finally, Section \ref{sec:numerical_exp} concerns the experimental validation and benchmarking of each method.

\section{Background: intrinsic Sobolev metrics on shape spaces}
\label{sec:background}
In this section, we introduce some background concepts and notations on spaces of parametrized shapes, as well as the family of invariant Sobolev metrics on those spaces and their associated geodesic equations. We consider the continuous setting. The discrete equivalents is the object of the next section. In what follows, we will be interested in parametrized shapes (curves or surfaces) that are immersed in some ambient Euclidean space $\R^d$ ($d\geq 2$). To make the exposition more concrete, we will first focus on the case of curves and then briefly present the corresponding definitions for surfaces in a separate subsection. We refer the reader to previous works for additional details~\cite{michor2007overview,Bauer2011,bauer2021intrinsic}.

\subsection{The space of immersed curves}
In this paper, an immersed curve in $\R^d$ is defined as a parametrization function $q:S^1 \to \R^d$, where $S^1 \approx \R \ \text{mod} \ 2\pi$ denotes the unit circle, that is assumed to be smooth and such that $q'(\theta) \neq 0$ for all $\theta \in S^1$. Note that the choice of parameter space $S^1$ amounts to considering closed curves in $\R^d$, but one could replace $S^1$ by, e.g., the open interval $(0,1)$ so as to represent open curves instead. While the framework detailed below does adapt almost identically to this setting, we shall still restrict to closed curves for simplicity of presentation. We denote the space of all such closed immersed curves as follows:
\begin{equation*}
    \text{Imm}(S^1,\R^d) \doteq \{q \in C^\infty(S^1,\R^d) \ | \ \forall \theta \in S^1, \ q'(\theta)\neq 0\}.
\end{equation*}

\noindent As an open subset of $C^\infty(S^1,\R^d)$, $\text{Imm}(S^1,\R^d)$ inherits a natural structure of (infinite-dimensional) Fr\'{e}chet manifold the tangent space of which at any $q \in \text{Imm}(S^1,\R^d)$ is identified with $C^\infty(S^1,\R^d)$ itself. In other words, a tangent vector to the manifold at $q$ can be naturally viewed as a vector field $h\in C^\infty(S^1,\R^d)$ defined along the curve parametrized by $q$.

A Riemannian metric on $\text{Imm}(S^1,\R^d)$ then consists in specifying at each $q$ a quadratic form $G_q(h,k)$ for $h,k \in C^\infty(S^1,\R^d)$, which smoothly depends on $q$. One of the key additional properties that one typically asks of such metrics in applications to shape analysis is \emph{reparametrization invariance}. This means specifically that for any reparametrization $\phi \in \text{Diff}(S^1)$, the group of smooth diffeomorphisms on $S^1$, and any $q,h,k$:
\begin{equation}
\label{eq:reparam_invariance}
    G_{q\circ \phi}(h\circ \phi, k \circ \phi) = G_q(h,k).
\end{equation}

\noindent This is indeed required so that the Riemannian metric and resulting distance can induce a corresponding metric and distance on the quotient space of shapes modulo reparametrizations~\cite{bauer2014overview}; we are not going to elaborate further on the specific construction of the quotient metric, as it is not needed for this paper. In order to satisfy~\eqref{eq:reparam_invariance}, one can build $G_q$ based on intrinsic differentiation and integration operators along $q$. The family of metrics introduced in~\cite{michor2007overview}, referred to as Sobolev-like metrics, take the general form:
\begin{equation}
    \label{eq:Sobolev_like_metrics}
    G^n_q(h,k) = \int_{S^1} \langle L_{n,q} h , k \rangle\,\mathrm{d}s,
\end{equation}

\noindent where $ds \doteq |q'(\theta)|d\theta$ is the arc length integration factor and $L_{n,q}$ is a pseudo-differential operator of order $2n$. More specifically, we will focus on the class of intrinsic Sobolev metrics. Introducing $D_s h \doteq h'(\theta)/|q'(\theta)|$ as the arc length derivative along $q$, the $n$-th order metrics on $\text{Imm}(S^1,\R^d)$ are those that can be written as:
\begin{equation}
    \label{eq:Sobolev_metrics_curves}
    G^n_q(h,k) \doteq \sum_{i=0}^{n} a_i \int_{S^1} \langle D_s^i h , D_s^i k \rangle ds  = \sum_{i=0}^{n} (-1)^i a_i \int_{S^1} \langle D_s^{2i} h , k \rangle ds,
\end{equation}

\noindent where $a_i \geq 0$ are given constant weight parameters such that $a_0 >0$ and $a_n >0$. Note that the second equality is just a consequence of the integration by parts formula and shows that those metrics are a special case of~\eqref{eq:Sobolev_like_metrics} where $L_{n,q} = \sum_{i=0}^{n} (-1)^i a_i D_s^{2i}$. It can also be seen as an $n$-th order Sobolev metric between the two vector fields $h$ and $k$, except for the presence of the arc length derivatives and integrals. This precisely makes $G_q^n$ depend on $q$ while being reparametrization invariant by a simple change of variable argument. In addition to parametrization, this family of metrics enjoys another desirable invariance, namely to the action of \emph{rigid motions} of $\R^d$. Indeed, for any $R \in O(d)$ and $u \in \R^d$, one can easily show that $G_{Rq+u}(Rh,Rk) = G_q(h,k)$. Yet, in some particular shape analysis problems, invariance to the rescaling of objects may also be relevant, which translates to the property that $G_{\lambda q}(\lambda h,\lambda k) = G_q(h,k)$ for any rescaling factor $\lambda >0$. This is not satisfied by the metrics of~\eqref{eq:Sobolev_metrics_curves}. One possible way to address this, as suggested by several works such as~\cite{younes2008metric,bruveris2017completeness}, is to reweigh the different terms based on the total length $\ell_q \doteq \int_{S^1} ds$ of the curve and consider:
\begin{equation}
    \label{eq:scinv_Sobolev_metrics_curves}
    \widetilde{G}^n_q(h,k) \doteq \sum_{i=0}^{n} a_i \ell_q^{2i-3} \int_{S^1} \langle D_s^i h , D_s^i k \rangle ds = \sum_{i=0}^{n} (-1)^i a_i \ell_q^{2i-3} \int_{S^1} \langle D_s^{2i} h , k \rangle ds.
\end{equation}

\noindent In our work, we shall tackle both constant coefficient~\eqref{eq:Sobolev_metrics_curves} and scale-invariant~\eqref{eq:scinv_Sobolev_metrics_curves} Sobolev metrics, as they have both proved relevant in various contexts.

The central focus of this paper is on the geodesics associated to the above Riemannian metrics. As in classical Riemannian geometry, these are characterized by geodesic evolution equations (which we will further detail below) resulting from the first-order optimality conditions for the minimization of the Lagrangian energy:
\begin{equation}
\label{eq:geod_energy}
    E(q) \doteq \int_0^1 G_{q(t)}^n(\partial_t q(t),\partial_t q(t)) dt,
\end{equation}

\noindent over time-dependent immersion paths $q \in H^1([0,1],\text{Imm}(S^1,\R^d))$ with fixed initial and terminal conditions, i.e., $q(0)=q_0$ and $q(1)=q_1$. Furthermore, an actual minimizer of~\eqref{eq:geod_energy} is called a minimizing geodesic while the minimum value is then the squared geodesic distance $d_{G^n}(q_0,q_1)^2$ between $q_0$ and $q_1$. Many previous works have examined the fundamental question of \emph{geodesic completeness}: the global existence of solutions to the geodesic equations for any given initial curve $q_0 = q(0)$ and vector field $h_0 = \partial_t q(0)$, for the manifold $\text{Imm}(S^1,\R^d)$ equipped with invariant Sobolev metrics. The following is an informal summary of geodesic completeness results of the space of immersed curves that can be found in~\cite{michor2006riemannian,bruveris2014geodesic,bruveris2017completeness}:

\begin{theorem}
\label{thm:geod_completeness}
Assume that $d \geq 2$. Then:
\begin{enumerate}[label=(\roman*),leftmargin=2em]
\item For $n=0$, the geodesic distance associated to the metrics $G^n$ in~\eqref{eq:Sobolev_metrics_curves} or $\widetilde{G}^n$ in \eqref{eq:scinv_Sobolev_metrics_curves} entirely vanishes on $\text{Imm}(S^1,\R^d)$.
\item For $n=1$, the geodesic distance is non-degenerate but $(\text{Imm}(S^1,\R^d),G^n)$ and $(\text{Imm}(S^1,\R^d),\widetilde{G}^n)$ are not geodesically complete.
\item For any $n\geq 2$, $(\text{Imm}(S^1,\R^d),G^n)$ and $(\text{Imm}(S^1,\R^d),\widetilde{G}^n)$ are geodesically complete. Moreover, there exists a minimizing geodesic between any $q_0,q_1$.
\end{enumerate}
\end{theorem}

In our context, it will therefore be natural to consider (constant coefficients and scale invariant) Sobolev metrics of order $n\geq 2$ as Theorem~\ref{thm:geod_completeness} then guarantees the global existence of solutions to the geodesic equations.

The geodesic equations themselves are nevertheless quite technical to derive explicitly. Let us just mention the result from~\cite{michor2007overview} in the particular case of planar curves ($d=2$) and metrics $G^n$ with $a_0=1$, $a_n >0$ and $a_1=\ldots=a_{n-1}=0$. Then, one obtains the following Hamiltonian equations for geodesics:
\begin{equation}
    \label{eq:inv_Hn_geod_eqs}
    \left\{
    \begin{aligned}
     &\partial_t q = h \\
     &\partial_t h = L_{n,q}^{-1}\Big(-\langle L_{n,q}(h), D_s h \rangle \, \mathbf{v} - \frac{|h|^2\kappa(q)}{2} \, \mathbf{n} - \langle D_s h , \mathbf{v} \rangle h \\
     &\qquad + \frac{a_n}{2} \sum_{j=1}^{2n-1} (-1)^{n+j} \langle D_s^{2n-j} h, D_s^{j} h \rangle \kappa(q) \, \mathbf{n}  \\
     &\qquad + (-1)^n a_n \sum_{j=1}^{2n-1} D_s^j(\langle D_s h, \mathbf{v} \rangle D_s^{2n-j}h) \Big)
    \end{aligned}
    \right.
\end{equation}

\noindent where $L_{n,q}$ is the operator on $C^\infty(S^1,\R^2)$ defined by $L_{n,q} = (\text{Id} + (-1)^n a_n.D_s^{2n})$, $\mathbf{v}$ and $\mathbf{n}$ are the unit tangent and inward normal vector fields to the curve $q$. We emphasize that this is a coupled system of nonlinear PDEs with up to $2n$ spatial derivatives that also contains the inverse differential operator $L_{n,q}^{-1}$ in the second equation. This makes such equations rather difficult to exploit both theoretically and in practice. As our proposed numerical approach is not directly based on the explicit form of these PDEs, we will not elaborate further on this.

\subsection{Immersed surfaces}
The above framework can further be extended to the construction of invariant metrics on parametrized 3D surfaces, as we briefly recapitulate in this section. Focusing again on closed objects, one considers smooth immersions in the space $\text{Imm}(S^2,\R^3)$, where $S^2$ is now the 2-sphere. That is to say, the set of $q \in C^\infty(S^2,\R^3)$ for which $dq(u)$ is full rank for all $u \in S^2$. Then, given $q \in \text{Imm}(S^2,\R^3)$, we denote $g_q$ and $\Delta_q$, respectively, the surface metric and Laplacian induced by $q$ on $S^2$, in other words the pullback of the ambient metric and of the Laplace--Beltrami operator on the surface $q(S^2)$. These can be written more explicitly in some local coordinates $(u_1,u_2)$ on $S^2$, with $g_q$ being the quadratic form of matrix $g_q = (dq(u_i) \cdot dq(u_j))_{i,j=1,\ldots,2}$ and, for any $f \in C^\infty(S^2,\R)$:
\begin{equation*}
    \Delta_q f = \frac{1}{|g_q|} \partial_{u_1}\left(\sqrt{|g_q|} g_q^{u_1u_2} \partial_{u_2} f \right).
\end{equation*}

\noindent Here, $|g_q|$ is the determinant of $g_q$, often denoted $\vol_q$ as it represents the induced volume/surface measure induced by $q$. The above Laplacian $\Delta_q$ then extends to vector fields $h \in C^\infty(S^2,\R^3)$ coordinate-wise in $\R^3$. We refer to, e.g.,~\cite{Bauer2011} for extra details on those definitions.

The family of $n$-th order standard (i.e., constant coefficients) invariant Sobolev metrics on $\text{Imm}(S^2,\R^3)$ is defined in similar fashion as for curves, namely for $h,k \in C^\infty(S^2,\R^3)$:
\begin{equation}
    \label{eq:Sobolev_metrics_surfaces}
    G^n_q(h,k) \doteq \sum_{i=0}^{n} (-1)^i a_i \int_{S^2} \langle \Delta_q^i h , k \rangle d\vol_q
\end{equation}

\noindent while the scale-invariant version is given by
\begin{equation}
    \label{eq:scinv_Sobolev_metrics_surfaces}
    \widetilde{G}^n_q(h,k) \doteq \sum_{i=0}^{n} (-1)^i a_i A_q^{2i-2} \int_{S^2} \langle \Delta_q^i h , k \rangle d\vol_q.
\end{equation}

\noindent Here, $A_q \doteq \int_{S^2} \vol_q$ is the total area of the surface $q(S^2)$. Note that both belong to the general class of metrics of the form \eqref{eq:Sobolev_like_metrics} (with integration over $S^2$ instead of $S^1$) where $L_{n,q} = \sum_{i=0}^{n} (-1)^i a_i \Delta_q^i$ and $L_{n,q} = \sum_{i=0}^{n} (-1)^i a_i A_q^{2i-2} \Delta_q^i$ respectively. For those metrics, similar to points (1) and (2) in Theorem~\ref{thm:geod_completeness} for curves, it follows from the results of~\cite[Sec.~7]{Bauer2011} that the corresponding Riemannian distance vanishes when $n=0$ but is non-degenerate as long as $n\geq 1$. The question of geodesic completeness, however, becomes vastly more intricate than in the case of curves. Although local well-posedness of the geodesic equations has been established for $n\geq 2$ (see \cite[Sec. 6.6]{Bauer2011}), it is currently not known whether those solutions are defined globally in time. In the present work, we still tackle the numerical integration of geodesics in the space of immersed surfaces, under the hypothesis that the underlying mathematical equations are well-posed.

\begin{remark}
We note that, in recent work~\cite{bauer2025completeness}, the authors introduce a variant of metrics on immersed surfaces for which they were able to prove geodesic completeness. The proposed metric is based on Sobolev terms from 0th to 3rd order and larger. It does not belong to the metrics described by~\eqref{eq:Sobolev_metrics_surfaces} or~\eqref{eq:scinv_Sobolev_metrics_surfaces}, since the weights on some of the terms also involve specific powers of the mean curvature of the surface $q$. Although we do not discuss those metrics further, we point out that the numerical framework developed here is flexible enough that it can be adapted to this class of geodesically complete metrics.
\end{remark}

\subsection{Examples of explicit geodesics}
Unfortunately, there are few examples of closed form geodesics for the above invariant Sobolev metrics that could be used to benchmark the proposed numerical schemes. However, one known exception are the geodesics between concentric circles or spheres. In what follows, we derive their precise form, which will become relevant for the experimental validation of Section~\ref{ssec:IVP_experiments}. Let us first consider the case of circles in $\R^2$ centered at the origin.
\begin{prop}
\label{prop:geod_circles}
Let $q_0(\theta) = (r_0 \cos(\theta) , r_0 \sin(\theta))$ and $q_1(\theta) = (r_1 \cos(\theta) , r_1 \sin(\theta))$ be two parametrized circles centered at the origin. Then the minimizing geodesic between $q_0$ and $q_1$ is given by $q(t,\theta) = (r(t) \cos(\theta) , r(t) \sin(\theta))$ in which:
\begin{itemize}[leftmargin=1.5em]
    \item For the standard metric $G^n$, the radius $r(t)$ satisfies the second-order ODE:
    \begin{equation*}
        \ddot{r}(t) = \frac{\sum_{i=0}^{n} (2i-1) a_i r(t)^{-2i}}{2\sum_{i=0}^{n} a_i r(t)^{1-2i}} \dot{r}(t)^2
    \end{equation*}
    \item For the scale-invariant metric $\widetilde{G}^n$, one has $\ddot{r}(t)=\dot{r}(t)^2/r(t)$, which has the explicit solution $r(t) = r_0^{1-t} r_1^t$.
\end{itemize}
\end{prop}

We provide a brief derivation in Appendix~\ref{sec:appendix_prop1}, as we are not aware of this result appearing in this exact form in the literature. One can notice that geodesics between circles in the case of the scale-invariant metrics are in fact independent of the coefficients $a_i$ or the order of the metric; they correspond to linearly interpolating the radii logarithms.
Note that one can derive a corresponding characterization for geodesics between spheres in $\R^3$, using a similar reasoning as in Appendix~\ref{sec:appendix_prop1} or by adapting the arguments in \cite[Sec.~9]{Bauer2011}.

\subsection{Conserved quantities}
Despite the lack of closed form expressions, there are still several conservation laws associated to geodesics which will also prove useful in the experimental validation of Section~\ref{ssec:IVP_experiments}. A first quantity that is conserved along any geodesic is the Riemannian energy $G_{q(t)}(h(t),h(t))$ itself, where $h(t) = \partial_t q(t)$---a consequence of optimality. Yet, there are extra conserved quantities along geodesics that originate from the invariances of the Sobolev metrics, as predicted by Noether's theorem. These are usually referred to as \emph{momenta} and their specific expressions are derived in the case of planar curves in~\cite{michor2007overview}. Since a very similar reasoning also applies to curves in $\R^d$ and 3D surfaces, we will simply list all those conserved momenta without justification.

First of all, from the reparametrization invariance of the metric, one obtains the following \emph{reparametrization momentum}:
\begin{equation}
    \label{eq:reparam_mom}
    \langle dq(t), L_{n,q}(h(t)) \rangle \vol_{q(t)}.
\end{equation}

\noindent This is a conserved quantity for any point on the parameter space $S^{p}$ (with $p=1$ or $2$ for curves and surfaces respectively). The translation invariance leads to the conservation of the \emph{linear momentum}:
\begin{equation}
    \label{eq:transl_mom}
    \int_{S^p} h(t) \, d\vol_{q(t)}.
\end{equation}

\noindent The invariance to the action of the isometry group $O(d)$ implies the conservation of the set of \emph{angular momenta} of the form $\int_{S^p} \langle A q , L_{n,q}(h(t)) \rangle d\vol_q$ for any skew-symmetric matrix $A \in \R^{d\times d}$. For our two main cases of interest ($d=2$ and $d=3$) this is specifically equivalent to the conservation of the single momentum:
\begin{equation}
\label{eq:angular_mom_2D}
    \int_{S^1} \langle J q(t) , L_{n,q(t)}(h(t)) \rangle d\vol_{q(t)}, \ \ \text{where } J=\begin{pmatrix} 0 & -1 \\ 1 & 0 \end{pmatrix}
\end{equation}

\noindent for $d=2$ and $p=1$, and the conservation of the three angular momenta:
\begin{equation}
\label{eq:angular_mom_3D}
\begin{aligned}
    &\int_{S^p} \langle J_x q(t) , L_{n,q(t)}(h(t)) \rangle d\vol_{q(t)}, \ \ \text{where } J_x=\begin{pmatrix} 0 & 0 & 0 \\ 0 & 0 & -1\\ 0 & 1 & 0\end{pmatrix} \\
    &\int_{S^p} \langle J_y q(t) , L_{n,q(t)}(h(t)) \rangle d\vol_{q(t)}, \ \ \text{where } J_y=\begin{pmatrix} 0 & 0 & 1 \\ 0 & 0 & 0\\ -1 & 0 & 0\end{pmatrix} \\
    &\int_{S^p} \langle J_z q(t) , L_{n,q(t)}(h(t)) \rangle d\vol_{q(t)}, \ \ \text{where } J_z=\begin{pmatrix} 0 & -1 & 0 \\ 1 & 0 & 0\\ 0 & 0 & 0\end{pmatrix}
\end{aligned}
\end{equation}

\noindent when $d=3$. Lastly, in the case of scale-invariant metrics $\widetilde{G}^n_{q}$, the additional invariance leads to the conservation of the \emph{scaling momentum}:
\begin{equation}
\label{eq:scaling_mom}
\int_{S^p} \langle q(t) , L_{n,q}(h(t)) \rangle d\vol_{q(t)}.
\end{equation}

\section{Discretization schemes}
\label{sec:discretization}
Next, we discuss the discretization of the above invariant Sobolev metrics and of their geodesic equations. This will be the basis of the numerical schemes for the initial and boundary value problems derived in Section~\ref{sec:numerical_approach}.

\subsection{Discrete curve and surface meshes}
In the rest of this paper, we will consider discrete curves modeled as polygons in $\R^d$ and surfaces encoded as triangulated meshes in $\R^3$. In contrast with several previous works which have rather relied on parametric models such as Fourier~\cite{beutler2025discrete} or B-splines~\cite{bauer2017numerical} for curves, or spherical harmonics in the case of closed surfaces~\cite{Jermyn2017}, this represents a more direct and unified approach for treating discrete geometric shapes of various nature.

We shall denote by $q=(v_1,v_2,\ldots,v_{N}) \in \R^{d \times N}$ the vertices of the discrete curve/surface (with $d=3$ in the surface case), $N$ being the total number of vertices. The mesh itself then encodes the connectivity between the vertices in the form of a set of faces $F$. Each $f \in F$ consists of an ordered list of $m$ distinct indices in $\{1,\ldots,N\}$ with $m=2$ for curves and $m=3$ for surfaces. In other words, each $f$ specifies, respectively, an oriented segment from the polygonal curve or a triangle from the triangulated surface. Following the general principles of discrete computational geometry, see, e.g.,~\cite{crane2018discrete}, we introduce the discrete length/area density at a face $f \in F$ defined by:
\begin{align*}
    &\vol_f = |v_j - v_i| \ \ \text{for } m=2 \text{ and } f=(i,j), \\
    &\vol_f = \frac{1}{2} \left|(v_j - v_i)\wedge (v_k-v_i) \right| \ \ \text{for } m=3 \text{ and } f=(i,j,k)
\end{align*}

\noindent as well as the corresponding discrete length/area density at a vertex $v \in V$:
\begin{equation*}
    \vol_v = \frac{1}{m}\sum_{f| v \in f} \vol_f.
\end{equation*}
The total length/area of the discrete shape $(q,F)$ is then $\Vol = \sum_{f \in F} \vol_{f} = \sum_{v \in q} \vol_v$.

Similarly, we introduce discrete versions of the differential operators along the shape $(V,F)$ that appear in the expression of the Sobolev metrics. Let us first focus on curves ($m=2$) for which we adopt the same setup as in \cite{cerqueira2024sobolev}. The discrete arclength derivative of a vector field $h=(h_1,\ldots,h_N) \in \R^{d \times N}$ over the vertices $q$ is defined as the vector field $D_{s,V} h$ over the faces $F$ given by:
\begin{equation*}
    (D_{s,q} \, h)_f = \frac{h_j-h_i}{|v_j-v_i|}, \ \ \text{for } f=(i,j).
\end{equation*}

\noindent Moreover, we define the arclength derivative $D_{s,F} h$ of a vector field $\check{h}$ over the faces $F$ as the vector field over vertices such that for any vertex $v \in V$:
\begin{equation*}
    (D_{s,F} \, \check{h})_v = \frac{\check{h}_{f^2} - \check{h}_{f^1}}{(\vol_{f^1}+\vol_{f^2})/2}.
\end{equation*}

\noindent Here, $f^1,f^2$ are the edges incident to $v$, with $f_1$ pointing towards $v$ and $f_2$ pointing away from it. Based on the above operators $D_{s,q}$ and $D_{s,F}$, one can define the discretized versions of $D_s^j h$ for a vector field $h$ on $q$ as:
\begin{equation*}
    D_s^{2i} h = (D_{s,F} \, D_{s,q})^{i} h, \ \  D_s^{2i+1} h = D_{s,q} (D_{s,F} \, D_{s,q})^{i} h.
\end{equation*}

\noindent Note that the composition operator $\Delta_q \doteq D_{s,F} \, D_{s,q}$ can be viewed as a discrete Laplace operator for vector fields over vertices of the curve.

For surfaces, we will mainly need a discrete version of the Laplace--Beltrami operator. Considering again a vector field $h$ defined on the vertices $q$ of the triangulated surface and following multiple past works such as~\cite{meyer2003discrete,crane2013digital,Hartman2023}, we define $\Delta_q h$ via the cotangent formula:
\begin{equation}
\label{eq:discr_Laplace_surf}
    (\Delta_q h)_v=\frac{1}{\vol_v}\sum\limits_{\substack{w|(v,w)\in E \\\text{ or }(w,v)\in E}}(\cot(\alpha_{vw})+\cot(\beta_{vw}))(h_v-h_w), \ \ v \in q,
\end{equation}

\noindent where $E$ is the set of edges of the triangulation and $\alpha_{vw}$ and $\beta_{vw}$ are the opposite angles to the edge $(v,w)$ or $(w,v)$ in the two triangles sharing this edge.

\begin{figure}
  \centering
  \includegraphics[width=0.9\textwidth]{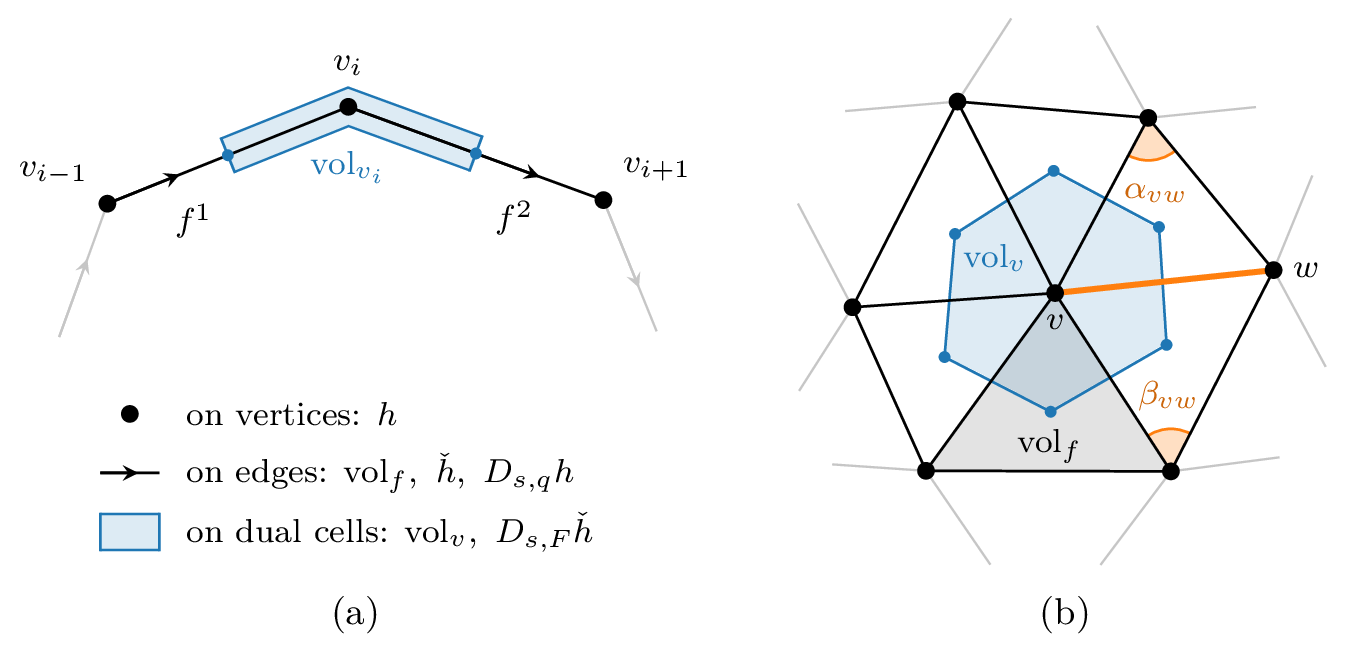}
  \caption{\textbf{Primal and Dual Cells:} (a)~A polygon and (b)~a triangulated
surface. Dual cells are \textcolor[HTML]{1F77B4}{blue}; the edge $(v,w)$ and its
opposite angles $\alpha_{vw}$, $\beta_{vw}$ are \textcolor[HTML]{FF7F0E}{orange}.}
  \label{fig:dual_cells}
\end{figure}

\subsection{Discrete Sobolev energy}
\label{ssec:discr_Sobolev}
Based on the previous definitions and notations, we can now write discrete equivalents to the invariant Sobolev metrics from Section~\ref{sec:background}. Letting $h$ and $k$ be two discrete vector fields on the vertices of the curve/surface, we introduce:
\begin{equation}
\label{eq:discr_cstcoeff_metrics}
    G^n_q(h,k) = \sum_{i=1}^{n} (-1)^i a_i \sum_{v \in q} \langle (\Delta_q^i h)_v, k_v \rangle \vol_v
\end{equation}

\noindent as well as the scale-invariant discrete metrics:
\begin{equation}
\label{eq:discr_scalinv_metrics}
    \widetilde{G}^n_q(h,k) = \sum_{i=1}^{n} (-1)^i a_i \Vol^{2i-m} \sum_{v \in q} \langle (\Delta_q^i h)_v, k_v \rangle \vol_v.
\end{equation}

\noindent We note that these are now finite-dimensional Riemannian metrics on $\R^{d \times N}$ which both take the form $\sum_{v \in q} \langle (L_{n,q} h)_v , k_v \rangle \vol_v$, where we shall use the common notation $L_{n,q}$ for the discrete linear operator on $\R^{d \times N}$ that is either $L_{n,q} = \sum_{i=1}^{n} (-1)^i a_i \Delta_q^i$ for the metrics~\eqref{eq:discr_cstcoeff_metrics} or $L_{n,q} = \sum_{i=1}^{n} (-1)^i a_i \Vol^{2i-m} \Delta_q^i$ for \eqref{eq:discr_scalinv_metrics}. For curves, this is also consistent with the discrete setting considered in \cite{cerqueira2024sobolev}.

The choice of discretization model introduced so far is in part supported by the following result (with proof in Appendix~\ref{sec:appendix_thm_conv_curve}), which guaranties asymptotic consistency between the discrete curve energy and the continuous counterpart from Section~\ref{sec:background} for invariant Sobolev metrics of order 2:

\begin{theorem}
\label{thm:metric_convergence_curve}
Let $q \in \mathrm{Imm}(S^1, \mathbb{R}^d)$ be a smooth immersed curve, and let
$h, k \in C^\infty(S^1, \mathbb{R}^d)$ be smooth vector fields along $q$.
For each $N$, let $0 = \theta_0 < \theta_1 < \dots < \theta_{N-1} < \theta_N = 2\pi$
be a partition of $S^1 = \mathbb{R}/2\pi\mathbb{Z}$ with increments
$\Delta\theta_i = \theta_{i+1} - \theta_i$, and let $(q^N, F^N)$ be the
polygonal curve with vertices $v_i = q(\theta_i)$ (indices modulo $N$) and edges
$f_i = [v_i, v_{i+1}]$. Equip the vertices with the discrete fields
$h_i = h(\theta_i)$ and $k_i = k(\theta_i)$.
If the mesh size satisfies
\begin{equation*}
\max_{0 \le i \le N-1} \Delta\theta_i \longrightarrow 0 \quad \text{as } N \to \infty,
\end{equation*}
then $G_{q^N}^2(h, k) \xrightarrow[N \rightarrow +\infty]{} G_q^2(h, k)$ (and similarly for $\widetilde{G}^n_q$).
\end{theorem}
\begin{proof}
See Appendix~\ref{sec:appendix_thm_conv_curve}.
\end{proof}

Similar to the question of geodesic completeness covered in the previous section, this issue of discrete approximation of the Sobolev metrics becomes significantly more involved in the case of 3D surfaces. The following theorem, which combines multiple results found in the literature, gives several sufficient (and more restrictive) conditions for the cotangent Laplacian based discretizations \eqref{eq:discr_cstcoeff_metrics} and \eqref{eq:discr_scalinv_metrics} to be consistent with the continuous expressions. Let us first recall the following definitions from \cite{hildebrandt2006convergence}. Let $\Gamma=q(S^2)$, for $q:S^2 \rightarrow \R^3$, be a smooth embedded surface and denote $\delta >0$ its reach. Then, given the tubular neighborhood $U=\{x\in\R^3 \ | \ d(x,S)<\delta\}$, the closest point projection $\pi:U \rightarrow \Gamma$ is well-defined and smooth on $U$. A triangulation of that surface is said to be a \textit{normal graph} over $\Gamma$ if the union of all triangle faces is at distance lower than $\delta$ from $\Gamma$ and the restriction of $\pi$ is then a bijection onto $\Gamma$. Now, given a sequence $(q^N,F^N)$ of triangulations that are normal graphs over $\Gamma$, we shall denote by $\Gamma^N$ the corresponding simplicial complexes in $\R^3$. The sequence $(\Gamma^N)$ is said to be \textit{totally normally convergent} to $\Gamma$ if it converges in Hausdorff distance to $\Gamma$ and $\|\mathbf{n}_{\Gamma^N} \circ (\pi|_{\Gamma^N})^{-1} - \mathbf{n}_\Gamma\|_{L^\infty(S)} \rightarrow 0$, where $\mathbf{n}_{\Gamma^N}$ is the piecewise constant normal vector field on $\Gamma^N$, and $\mathbf{n}_{\Gamma}$ the normal vector field over $\Gamma$. Furthermore, we remind that $(\Gamma^N)$ is called \textit{shape regular} when there exists $\sigma_{sr}>0$ such that for all $N$ and any triangle $f\in\Gamma^N$, $\frac{\text{diam}(f)}{\text{inrad}(f)} \leq \sigma_{sr}$, where $\text{inrad}(f)$ denotes the inradius of triangle $f$.
With these definitions, one can recover the following approximation result for the class of metrics of order one:
\begin{theorem}
\label{thm:metric_convergence_surface}
    Let $\Gamma=q(S^2)$ be a smooth embedded surface in $\R^3$ and $h,k$ smooth vector fields on that surface. Assume that $\Gamma^N=(q^N,F^N)$ is a sequence of discrete meshes sampled on $\Gamma$, shape regular, and such that $\Gamma^N$ are normal graphs totally normally convergent to $\Gamma$ and with $\lim_{N \rightarrow +\infty} \max_{f \in F^N} \text{diam}(f) = 0$. Then $G^1_{q^N}(h,k) \xrightarrow[N \rightarrow +\infty]{} G^1_q(h,k)$ (and similarly for $\widetilde{G}^n_q$).
\end{theorem}
\begin{proof}
See Appendix~\ref{sec:appendix_thm_conv_surface}.
\end{proof}
Note that the result of Theorem \ref{thm:metric_convergence_surface}, unlike the case of curves, involves assumptions on the mesh sequence despite being a priori only restricted to first-order metrics. We expect that, with even stronger mesh conditions, one could possibly obtain a similar conclusion for second-order metric as well, but we leave the precise analysis of this case to future work. Extending Theorems \ref{thm:metric_convergence_curve} and \ref{thm:metric_convergence_surface} to metrics of order $3$ and higher, however, would most likely require introducing different discretization schemes for the differential operators.

\subsection{Discrete Hamiltonian equations}
We next examine the description of the geodesics associated to the previous discrete Sobolev energies. Similar to the continuous model, we look for the minimizers of
\begin{equation*}
    E(q) = \int_0^1 \sum_{v \in q(t)} \langle (L_{n,q(t)} h(t))_v , h(t)_v \rangle \vol_v dt,
\end{equation*}

\noindent over all trajectories $q \in H^1([0,1],\R^{d \times N})$. This is now a finite-dimensional optimal control problem with the control $h(t) = \dot{q}(t) \in \R^{d \times N}$ and Lagrangian $L(q,h) = \sum_{v \in q} \langle (L_{n,q} h)_v , h_v \rangle \vol_v$. From a direct application of the Pontryagin maximum principle (or alternatively the Euler-Lagrange equations), one shows that any minimizer must satisfy the following coupled system of (reduced) Hamiltonian ODEs:
\begin{equation}
\label{eq:Hamiltonian_discr}
\left\{
\begin{aligned}
\dot{q}(t) &= \frac{\partial H}{\partial p}(p(t),q(t)), \\
\dot{p}(t) &= - \frac{\partial H}{\partial q}(p(t),q(t)).
\end{aligned}
\right.
\end{equation}

\noindent Here, $p(t) = (\vol^{q(t)} L_{n,q(t)}) h(t)$ denotes the costate (or momentum), $\vol^q$ denoting the diagonal matrix with diagonal entries $\vol_v$ for $v \in q$, and the reduced Hamiltonian function is $H(p,q) = \frac{1}{2} \langle (\vol^q L_{n,q})^{-1}p , p \rangle = \frac{1}{2} L(q,h)$. Note that the first equation in~\eqref{eq:Hamiltonian_discr} then simply reduces to $\dot{q}(t) = (\vol^{q(t)} L_{n,q(t)})^{-1}p(t) = h(t)$, as expected. On the other hand, the computation of $\partial H / \partial q$ in the second equation is not straightforward as it involves the derivative of the operator $L_{n,q}$ with respect to $q$. We shall discuss this point in more details in the next section.

\section{Numerical approaches and implementations}
\label{sec:numerical_approach}

\subsection{Initial value problem/exponential map}
\label{ssec:IVP_numerics}
We will first tackle the numerical approximation of solutions to the initial value problem (IVP) associated to the discrete geodesic equations derived above, and describe the Python implementation we propose for it. This amounts to integrating the nonlinear system of Hamiltonian ODEs \eqref{eq:Hamiltonian_discr} for a given initial discrete curve $q_0$ and initial costate $p_0$ (or equivalently the initial vector field $h_0 = L_{n,q_0}^{-1} p_0$), from which one obtains the \textit{exponential map} associated to the Riemannian metric as $\exp_{q_0}(th_0)=q(t)$. It can be computed, a priori, based on any numerical ODE integration scheme. There are, however, several difficulties to take into account. One is the dimensionality of the problem as $(p(t),q(t))$ is of dimension $2Nd$ which can amount to potentially 10k to 100k variables in the case of 3D surfaces. Another is the specific set of computations involved in the evaluation of the Hamiltonian and its derivatives.

The system's dimensionality imposes a difficult tradeoff between the desired accuracy for the solution and the acceptable computation time needed to obtain a single geodesic. This is particularly relevant in this work as our goal is to leverage the IVP solver to tackle more advanced tasks such as parallel transport or geodesic regression. In particular, implicit/symplectic integrators, despite their overall better stability properties and the possibility of enforcing conservation of the Hamiltonian, result in high-dimensional systems of nonlinear equations to solve at each time step, which often become prohibitively expansive in our context. For all the rest of the paper, let us assume a given time discretization defined over $K+1$ equally spaced time points $t_0=0,t_1 = \Delta t,\ldots,t_{K+1}=1$, with constant time step $\Delta t = 1/K$.  In the experiments of Section \ref{ssec:IVP_experiments}, we will evaluate and benchmark multiple choice of time integrators for \eqref{eq:Hamiltonian_discr}. These will include the classical \textit{explicit and implicit Euler} as well as \textit{Runge-Kutta} 4 (RK4) schemes. We shall also consider the \textit{leapfrog integrator} defined by the following iteration:
\begin{align*}
p(t_{k+1/2}) &= p(t_k) - \frac{\Delta t}{2} \frac{\partial H}{\partial q}(p(t_k),q(t_k)), \\
q(t_{k+1}) &= q(t_{k}) + \Delta t \frac{\partial H}{\partial p}(p(t_{k+1/2}),q(t_k)), \\
p(t_{k+1}) &= p(t_{k+1/2}) - \frac{\Delta t}{2} \frac{\partial H}{\partial q}(p(t_{k+1/2}),q(t_{k+1})).
\end{align*}
for $k=0,\ldots,K$. Although explicit, the scheme is known to be symplectic for Hamiltonians $H(p,q)$ that are separable in $p$ and $q$, which is not the case here, however. A final integration method we will include in our comparison is the implicit midpoint scheme consisting of the iteration:
\begin{align*}
&q(t_{k+1}) = q(t_{k}) + \Delta t \frac{\partial H}{\partial p}\left(p(t_{k+1/2}),q(t_{k+1/2})\right), \\
&p(t_{k+1}) = p(t_{k}) - \Delta t \frac{\partial H}{\partial q}\left(p(t_{k+1/2}),q(t_{k+1/2})\right),\\
&\text{where } p(t_{k+1/2}) = \frac{p(t_{k}) + p(t_{k+1})}{2}, \ q(t_{k+1/2}) = \frac{q(t_{k}) + q(t_{k+1})}{2}.
\end{align*}
The joint update on $q(t_{k+1})$ and $p(t_{k+1})$ is implicit which thus involves technically solving a $2Nd$-dimensional nonlinear system of equations. In order to make this numerically practical, we replace that step by a fixed number of iterations of the Picard fixed point scheme associated to that nonlinear system. In our experiments, we specifically use 10 iterations starting from the initialization $(p(t_k),q(t_k))$ as the desired update $(p(t_{k+1}),q(t_{k+1}))$ is expected to remain close to the value at the previous time step.

Each method described above still requires the evaluation of the Hamiltonian function $H(p,q)$ and of its derivatives with respect to $q$. At each time step $t_k$, one first computes the vector field $h(t_k)$ from the momentum via the relation $h(t_k) = (\vol^{q(t_k)}L_{n,q(t_k)})^{-1}p(t_k)$, in other words by solving $d$ linear systems of size $N \times N$ and with matrix $\vol^{q(t_k)} L_{n,q(t_k)}$. From the definition of Section \ref{ssec:discr_Sobolev}, we note that this is typically a very sparse matrix, at least when the order $n$ of the metric is not too large. Thus the linear system can generally be tackled efficiently using the solve function of the Pytorch linalg library, or, for very large number of vertices $N$, based on the conjugate gradient iterative scheme. From $h(t_k)$, the Hamiltonian is computed as $H(p(t_k),q(t_k))= \frac{1}{2} \langle h(t_k), p(t_k) \rangle$. Lastly, to obtain the partial derivatives $\frac{\partial H}{\partial q}$ that appear in the update equation of the momentum variable, we leverage the automatic differentiation routines of the Pytorch library, namely we call the autograd function directly on the Hamiltonian $H$. We summarize our approach for IVP via Pseudocode in Algorithm \ref{alg:IVP}.

\begin{algorithm}[]
\caption{Geodesic Initial Value Problem}
\label{alg:IVP}
\begin{algorithmic}
\Procedure{Geodesic\_IVP}{$q_0, h_0, K, \mathcal{I}$}
  \Statex $q_0$ : initial discrete curve
  \Statex $h_0$ : initial vector field
  \Statex $K$ : number of time steps, $\Delta t = 1/K$
  \Statex $\mathcal{I}$ : chosen time integrator, e.g.\ leapfrog or RK4
  \State $h(p,q) = (\vol^{q} L_{n,q})^{-1} p$
  \State $H(p,q) = \frac{1}{2} \langle h(p,q), p \rangle$
  \State $\frac{\partial H}{\partial p} = h$ and $\frac{\partial H}{\partial q} = \text{autograd}(H)$
  \State Set $q(t_0) = q_0$ and $p(t_0) = \vol^{q_0} L_{n,q_0} h_0$
  \For{$k = 0, \ldots, K-1$}
    \State $(p(t_{k+1}), q(t_{k+1})) = \mathcal{I}(p(t_k), q(t_k), \Delta t, H)$
  \EndFor
  \State \Return $q = [q(t_0), q(t_1), \ldots, q(t_K)]$
\EndProcedure
\end{algorithmic}
\end{algorithm}

\subsection{Boundary value problem/logarithm map}
Let us now consider the boundary value problem (BVP). In this case, given two shapes \(q_0\) and \(q_1\), one seeks a geodesic $q(t)$ that connects them. When this geodesic is unique, its initial velocity $h_0 = \dot{q}(0)$ identifies with the \textit{logarithm map} $\log_{q_0}(q_1)$ of the Riemannian metric. Deriving a stable and robust numerical approach for the BVP is equally crucial as it is required for several subsequent tasks, including parallel transport, geodesic regression, and other statistical methods leveraging tangent-space representations including, for example, tangent PCA.

Previous works such as \cite{bauer2017numerical,Hartman2023,beutler2025discrete} have proposed \textit{path straightening} schemes (also known as trajectory optimization in optimal control \cite{Kelly2017}), in which one estimates the successive intermediate states $q(t_1),\ldots q(t_{K})$ so as to minimize the discrete path energy. Although these approaches are simple to design and implement, they often lead to only a rough approximation of the geodesic boundary value problem, with estimated solution trajectories that can typically fail to preserve the Riemannian energy or other conserved quantities adequately, as the numerical experiments of Section \ref{ssec:BVP_numerics} will show. As an alternative, our goal, in this work, is to investigate \textit{geodesic shooting} schemes in which the optimization is restricted to trajectories that already satisfy \eqref{eq:Hamiltonian_discr}. These are usually referred to as "discretize-then-optimize" schemes since, contrary to path straightening, they exploit the theoretical optimality conditions for geodesics given by the Hamiltonian equations. Arguably, the simplest approach is to parametrize any geodesic from the known $q_0$ by some unknown initial costate $p_0 \doteq p(0)$ which one can then find by solving:
\begin{equation}
\label{eq:simple_shooting}
    \text{minimize}_{p_0 \in \R^{d \times N}} \,  \|q(t_{K+1}) - q_1\|^2
\end{equation}
where $(p(t),q(t))$ is obtained by numerical integration of the IVP with initial conditions $(p_0,q_0)$ based on any of the schemes from the previous section.
In other words, one simply minimizes the squared $L^2$ norm between the terminal shape $q(t_K)$ and the target $q_1$, i.e. the sum of squared differences between their vertices, in order to find $p_0$ and $h_0$ satisfying $\exp_{q_0}(h_0) \approx q_1$.
However, this approach, usually referred to as the simple shooting method, is known to result in difficult optimization problems with potentially many local minima. Thus, standard optimization methods are often very sensitive to the initialization of $p_0$ or $h_0$ and can yield suboptimal solutions, as the experiments of Section \ref{ssec:BVP_numerics} illustrate.

A natural way to address this shortcoming is to find some better initialization (or warm start) for the costate $p_0$ than the default zero vector. One strategy consists in using the output of the trajectory optimization approach described previously. Namely, from the computed trajectory $q_0=q(t_0),q(t_1),\dots,q(t_{K+1})=q_1$, we set the initialization:
\begin{equation}
\label{eq:initialization_p0}
h_0^{\text{init}} = \frac{q(t_1)-q_0}{\Delta t}, \ \ p_0^{\text{init}} = L_{n,q_0} \, h_0^{\text{init}}.
\end{equation}
As we stated previously, the IVP solution starting from $(q_0,p_0^{\text{init}})$ can deviate from the estimated trajectory optimization path, due to the latter being only an approximate geodesic, and therefore this IVP solution will typically miss (by a potentially non-negligible margin) the target $q_1$. Yet, one could use $p_0^{\text{init}}$ as starting point to the problem \eqref{eq:simple_shooting}, with the optimization scheme then acting as an endpoint correction procedure. Empirically, we have found this simple warm start approach to be still insufficient in our context; there are indeed a number of cases in which the actual optimizer remains substantially different from $p_0^{\text{init}}$, again leading to suboptimal solutions or convergence issues.

In order to obtain a more robust method for solving the BVP, we will combine the previous ideas with a multi-step iterative refinement scheme, which we now describe in details. As mentioned above, we first compute an approximate time-discrete solution $q(t_1),\ldots q(t_{K})$ via path straightening using a relatively coarse time resolution (typically $K=10$). To do so, one minimizes the discrete time energy
\[
E(q(t_1),\ldots q(t_{K})) = \sum_{k=0}^{K-1} G_{q(t_k)}\bigl(q(t_{k+1})-q(t_k),\;q(t_{k+1})-q(t_k)\bigr)
\]
with $q(t_0)=q_0$ and $q(t_K)=q_1$ fixed. We specifically use the limited memory BFGS (L-BFGS) quasi-Newton scheme to find an approximate minimizer. The resulting path is further reparameterized so that each of its \(K\) time intervals have equal Riemannian metric lengths. The resulting path is then used to obtain some initialization for the initial momentum according to \eqref{eq:initialization_p0}. Now, rather than directly solving \eqref{eq:simple_shooting} to reach the final target \(q_1\), the idea is to proceed through each intermediate shape along the path sequentially. At each continuation stage \(k=1,\dots,K\), using warm start initializations for \(p_0\) and $h_0$ given by the solution from the previous stage, we solve for $\exp_{q_0}(h_0)=q_k$ via a damped fixed-point iteration of the form:
\[h \leftarrow h+\alpha\bigl(q_k-\exp_{q_0}(h_0)\bigr).
\]
where the damping parameter $0<\alpha<1$ is selected, at each iteration, following a step-halving line search scheme to ensure a decrease in the relative endpoint error. This fixed point approach has the advantage of only requiring one evaluation of the IVP/exponential map from Section \ref{ssec:IVP_numerics} per iteration; we here use a more refined time sampling than for path straightening in order to guarantee sufficient accuracy.

Yet, in some cases, this damped residual iteration can prove insufficient to reach an endpoint error below the desired tolerance. In such situations, we follow the fixed-point scheme by a higher-order matrix-free Newton-Krylov method from the \texttt{scipy.optimize.root} library, applied to the function $F(h)=\exp_{q_0}(h)-q_k$. Note that Jacobian-vector products are here approximated by finite differences of \(F\) and the resulting linear systems are solved with LGMRES. We summarize our approach for BVP via Pseudocode in Algorithm \ref{alg:BVP}.

\begin{algorithm}[]
\caption{Geodesic Boundary Value Problem}
\label{alg:BVP}
\begin{algorithmic}
\Procedure{Geodesic\_BVP}{$q_0, q_1, K$}
  \Statex $q_0, q_1$ : initial and target discrete curves
  \Statex $K$ : number of time steps, $t_k = k/K$
  \State Set $q(t_k) = q_0 + t_k (q_1 - q_0)$ for $k = 0, \ldots, K$
  \State $q = \text{L-BFGS}(q, E)$ with $q(t_0), q(t_K)$ fixed
  \State Reparameterize $q$ to equal metric lengths
  \State Set $h = q(t_1) - q_0$
  \For{$k = 2, \ldots, K$}
    \State $\exp_{q_0}$ : Algorithm~\ref{alg:IVP} with  refined time discretization
    \State Iterate $h \gets h + \alpha\,(q(t_k) - \exp_{q_0}(h))$
    \State If not converged, use Newton-Krylov
  \EndFor
  \State \Return $h_0 = h$ and $q(t) = \exp_{q_0}(t h_0)$
\EndProcedure
\end{algorithmic}
\end{algorithm}

\subsection{Parallel transport}
\label{ssec:PT_numerics}
The concept of \textit{parallel transport} is a key tool in Riemannian geometry which allows one to transport a tangent vector at a given point along any curve on the manifold passing by that point. In situations where the Levi-Civita connection and Christoffel symbols of the metric are neither available in closed form nor cheap to evaluate (as is the case for shape spaces), it is common to rely on approximate \textit{ladder} schemes \cite{ehlers1972geometry,kheyfets2000schild,lorenzi2011schild,Lorenzi2014,guigui2022numerical,beutler2025discrete} that only require the exponential and logarithm maps. The setup and notations we adopt in this section are the following: we assume that a geodesic path $t \mapsto q(t) \in \R^{d \times N}$ for $t\in[0,1]$ together with a vector field $k_0$ at $q_0=q(0)$ are given. We write $z_0 = \exp_{q_0}(k_0)$ and divide the geodesic path $q$ into $M$ segments with endpoints $q_i=q(i/M)$, $i=0,\dots,M$, and denote by $k_i$ the transported vector at the point $q_i$. Ladder schemes then consist in iteratively computing $k_1,k_2,\ldots$ We will specifically consider and implement the Schild's and the pole ladder schemes which are briefly presented in the paragraphs below.

\begin{figure}[h]
  \centering
  \includegraphics[width=\textwidth]{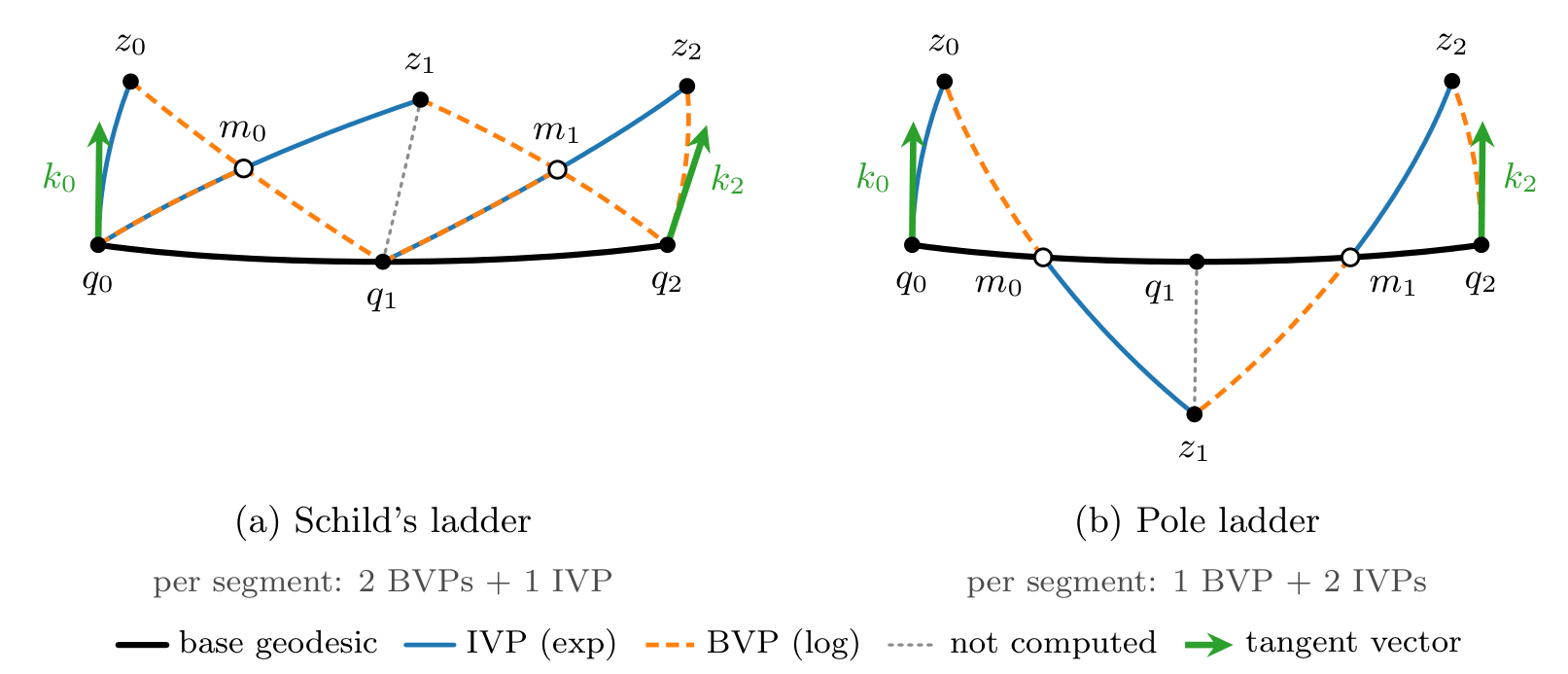}
  \caption{\textbf{Schild's Ladder and Pole Ladder:} Transport of $k_0$ (\textcolor[HTML]{2CA02C}{green}) along a geodesic (black) with two segments; each point stands for a shape. IVPs are \textcolor[HTML]{1F77B4}{blue}, BVPs \textcolor[HTML]{FF7F0E}{orange} and dashed, and the geodesics to the transported vector at $q_1$, which neither ladder computes, dotted gray.}
  \label{fig:pt_ladders}
\end{figure}

\textit{Schild's ladder} \cite{ehlers1972geometry,kheyfets2000schild,lorenzi2011schild} consists in building geodesic parallelograms on each segment. At step $i$, it computes the midpoint $m_i$ of the geodesic from $z_i$ to $q_{i+1}$, then finds the geodesic from $q_i$ to $m_i$ and extrapolates it to twice the length in order to obtain $z_{i+1}$, as illustrated in Figure \ref{fig:pt_ladders}(a). Mathematically, this means:
\[
m_i=\exp_{z_i}\bigl(\tfrac12\log_{z_i}(q_{i+1})\bigr),\qquad z_{i+1}=\exp_{q_i}\bigl(2\log_{q_i}(m_i)\bigr).
\]
At last, the method returns $k_M=\log_{q_M}(z_M)$ which is the resulting approximation of the parallel transport of $k_0$ along $q(t)$ at point $q_M=q(1)$. Each step then involves the computation of one midpoint (equivalent to the cost of a geodesic BVP) as well as one BVP and one IVP to obtain $z_{i+1}$. We note that this is the general scheme used in the case of Sobolev metrics on curves in~\cite{beutler2025discrete} and on surfaces in \cite{Hartman2023}.

The \textit{pole ladder} scheme of \cite{Lorenzi2014,guigui2022numerical} uses each segment of
the main geodesic as one diagonal of the geodesic parallelogram, its midpoint acting
as the pole where the two diagonals intersect, as we illustrate in Figure \ref{fig:pt_ladders}(b). Specifically, the i-th rung of the ladder consists in taking the midpoint $m_i=q\bigl(\tfrac{2i+1}{2M}\bigr)$ of the i-th segment, computing the reflection $z_{i+1}$ of $z_i$ with respect to $m_i$. This corresponds to the following update:
\[
z_{i+1}=\exp_{m_i}\bigl(-\log_{m_i}(z_i)\bigr).
\]
The method eventually returns $k_M=(-1)^M\log_{q_M}(z_M)$, and the sign flip accounts for the total number of reflections applied. Each step of the pole ladder scheme then involves the computation of one IVP and BVP, excluding the computation of the midpoint $m_i$ which is here on the reference geodesic and thus usually available in advance.

The convergence and convergence rates, as the number of rungs $M$ increases, of the Schild's and pole ladder schemes on finite-dimensional manifolds are studied in e.g. \cite{guigui2022numerical}, to which we refer the reader for more details.
We will provide some empirical evaluation of both methods for computing parallel transport on shapes in the result section \ref{ssec:PT_experiments} below.

\raggedbottom

\section{Numerical experiments}
\label{sec:numerical_exp}

\subsection{Initial value problem (IVP)}
\label{ssec:IVP_experiments}
Our first set of experiments concern the solutions of the initial value problem. First, we compare the result of our proposed solver with the ground truth equations given by Proposition \ref{prop:geod_circles} in the case of circles and those of \cite[p.~432]{Bauer2011} for concentric spheres. We then compare the different time integrators of Section~\ref{ssec:IVP_numerics} against each other as well as with the discrete geodesic calculus (DGC) method of~\cite{bauer2017numerical,Hartman2023,beutler2025discrete}, based on their computational cost and how well they preserve energy and momenta.

\subsubsection{Comparison with ground-truth solutions}
\begin{figure}[h]
  \centering
  \includegraphics[width=0.49\textwidth]{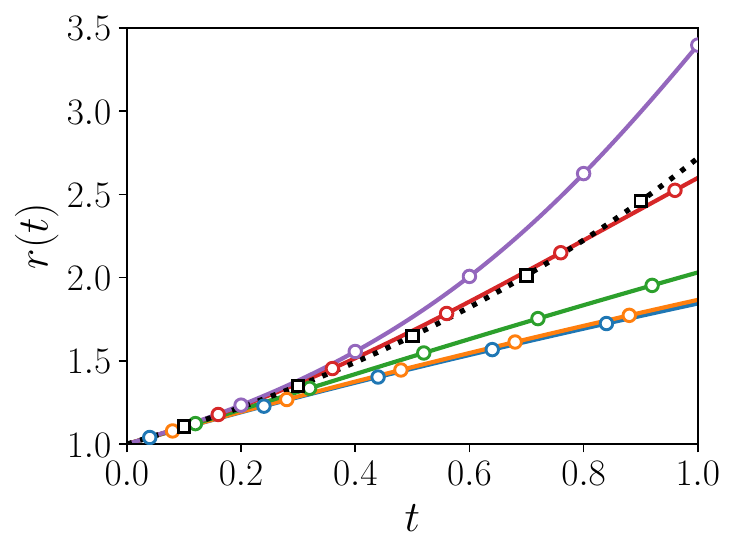}\hfill
  \includegraphics[width=0.49\textwidth]{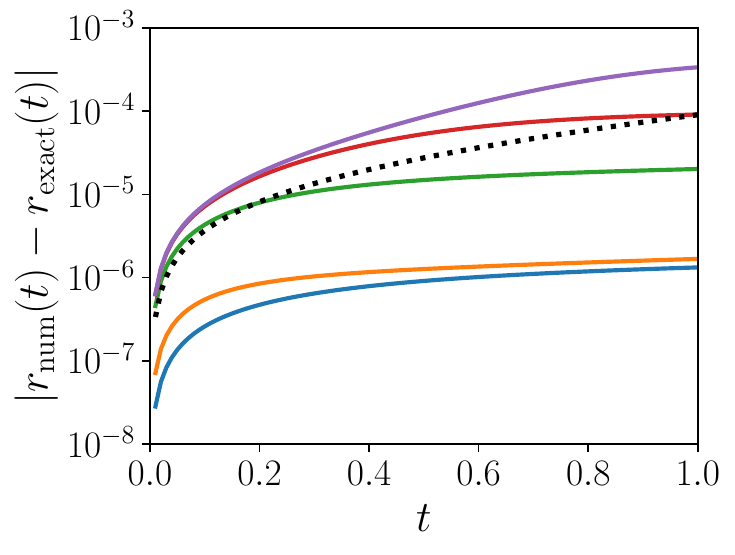}
  \caption{ \textbf{Comparison with Ground-Truth Solutions for Curves.}
Left: radial evolution of a unit circle ($r_0=\dot{r}_0=1$) under the second-order metric with $a_0=1$, $a_1=0$, and $a_2=10^{-2}$ (\textcolor[HTML]{1F77B4}{blue}), $10^{-1}$ (\textcolor[HTML]{FF7F0E}{orange}), $1$ (\textcolor[HTML]{2CA02C}{green}), $10$ (\textcolor[HTML]{D62728}{red}), and $10^2$ (\textcolor[HTML]{9467BD}{purple}), along with the scale-invariant metric (\textcolor{black}{black dotted}), which is independent of $a_2$. Right: error between the computed radius and ground truth.}
  \label{fig:groundtruth_curves}
\end{figure}

\begin{figure}[h]
  \centering
  \includegraphics[width=0.48\textwidth]{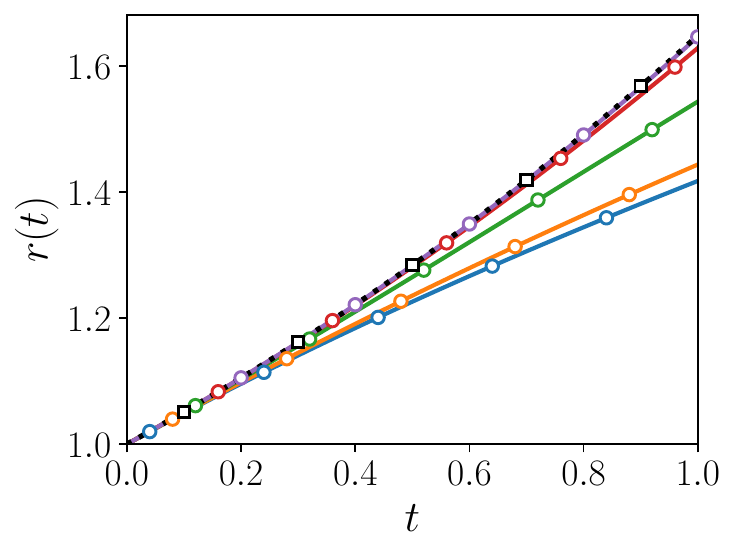}\hfill
  \includegraphics[width=0.48\textwidth]{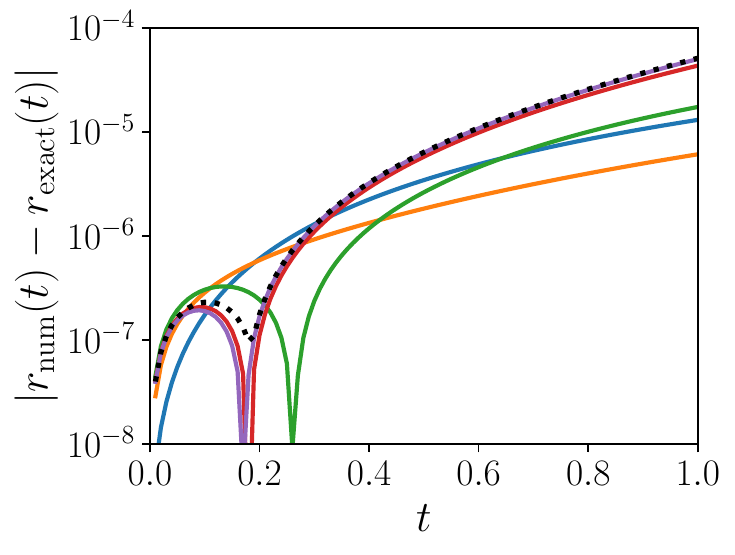}
  \caption{\textbf{Comparison with Ground-Truth Solutions for Surfaces:}
Radial evolution of a unit sphere ($r_0=1, \dot{r}_0=1/2$) under the second-order metric with $a_0=1$, $a_1=0$, and $a_2=10^{-2}$ (\textcolor[HTML]{1F77B4}{blue}), $10^{-1}$ (\textcolor[HTML]{FF7F0E}{orange}), $1$ (\textcolor[HTML]{2CA02C}{green}), $10$ (\textcolor[HTML]{D62728}{red}), and $10^2$ (\textcolor[HTML]{9467BD}{purple}), along with the scale-invariant metric (\textcolor{black}{black dotted}), which is independent of $a_2$.}
  \label{fig:groundtruth_surfaces}
\end{figure}

Given the analytical expressions of the solutions in the case of circles and spheres, we compare the evolution of the mean norm of the vertices along the computed sequence of curves and the true radius. Figures \ref{fig:groundtruth_curves} and \ref{fig:groundtruth_surfaces} display the radius evolution and pointwise errors for the scale-invariant metric and the standard second-order metric with varying choices of $a_2$.

On the left of Figure \ref{fig:groundtruth_curves}, we show the evolution of the circle radius $r(t)$, together with the ground-truth solutions displayed as lines. The latter are obtained via a high-accuracy solution of the reduced ODE on the radius given by Proposition \ref{prop:geod_circles} and \cite[p.~432]{Bauer2011} (or from the exact expression in the case of the scale-invariant metric). On the right, we show the pointwise error of our solver with respect to the ground-truth ODE solution.

Figure \ref{fig:groundtruth_surfaces} presents a similar experiment and results for the case of spheres in $\R^3$. For the numerical solution, we use an icosphere with 642 vertices and 100 time steps, with the resulting average radius shown as markers on the left plot. On the right plot, we again display the pointwise error of our solver relative to the ground truth. For the scale-invariant metric, we report the maximum error across all values of $a_2$. Notably, for $a_2 \geq 1$, the error changes sign once, appearing as a dip where the positive time-discretization error is overtaken by the negative mesh error. The latter is independent of the time step and decreases under mesh refinement. These comparison experiments demonstrate that our method accurately reproduces the ground-truth solutions.

\subsubsection{Comparison of time integrators}
\begin{figure}[h]
  \centering
  \includegraphics[width=0.43\textwidth]{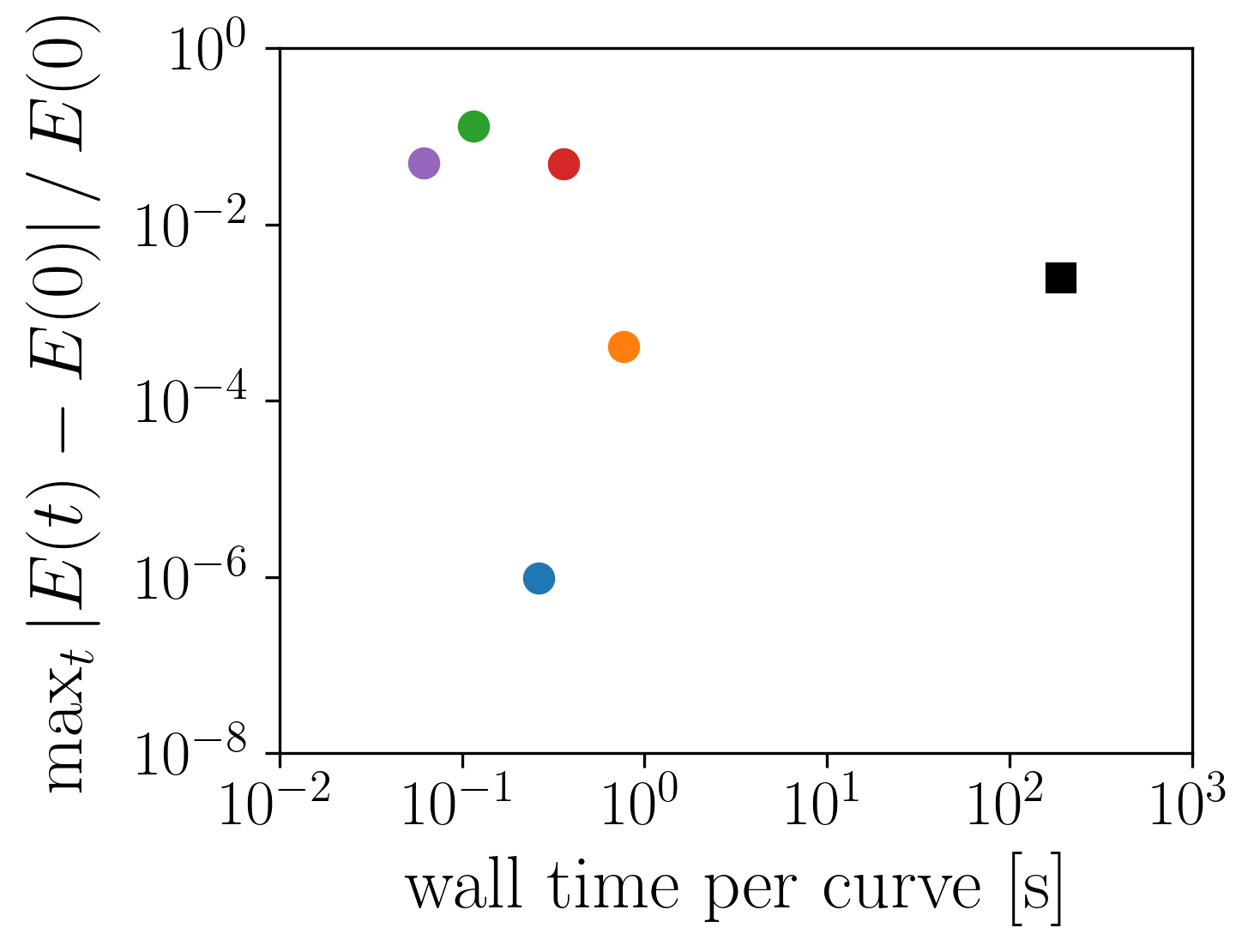}\hfill
  \includegraphics[width=0.43\textwidth]{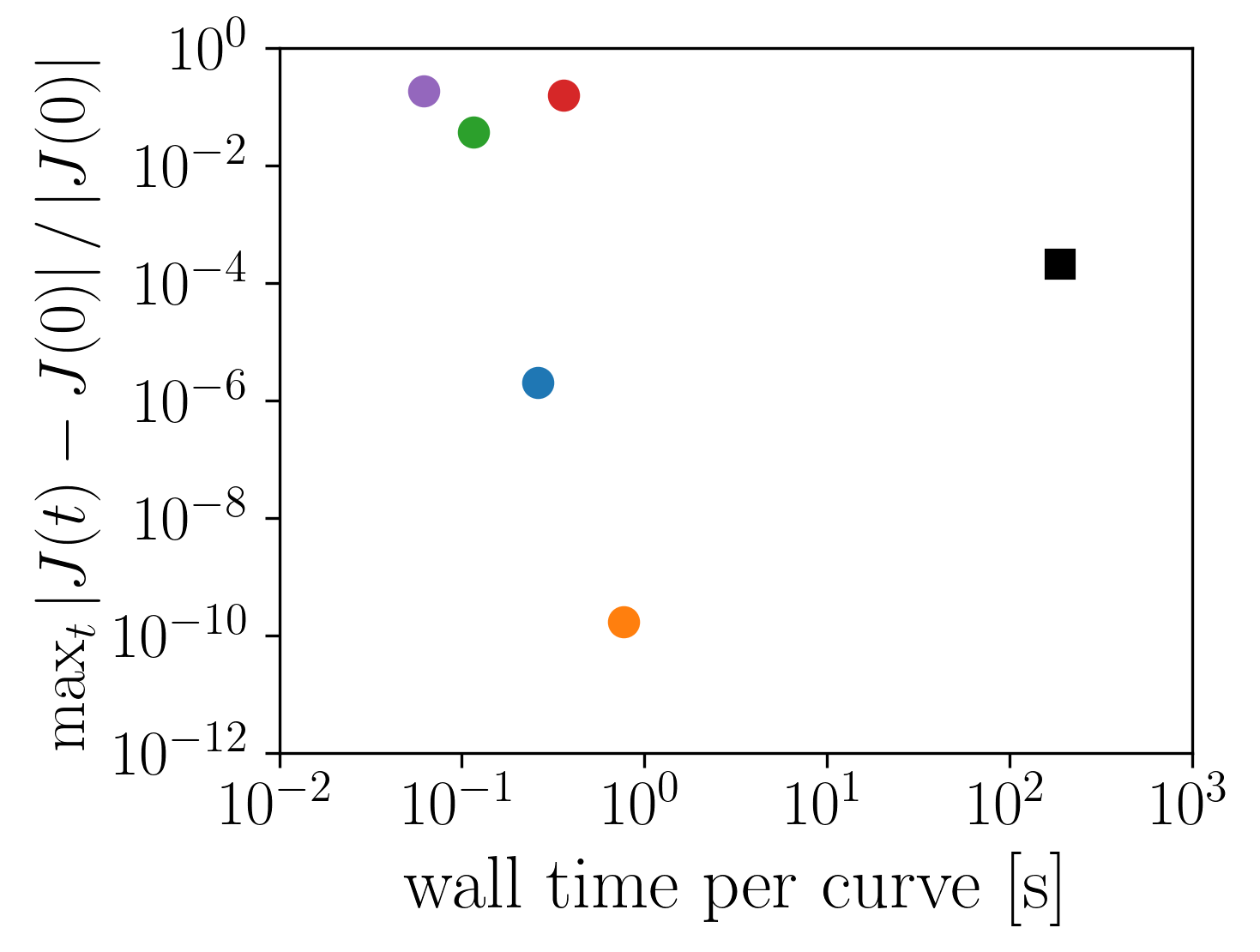}\\[6pt]
  \includegraphics[width=1.00\textwidth]{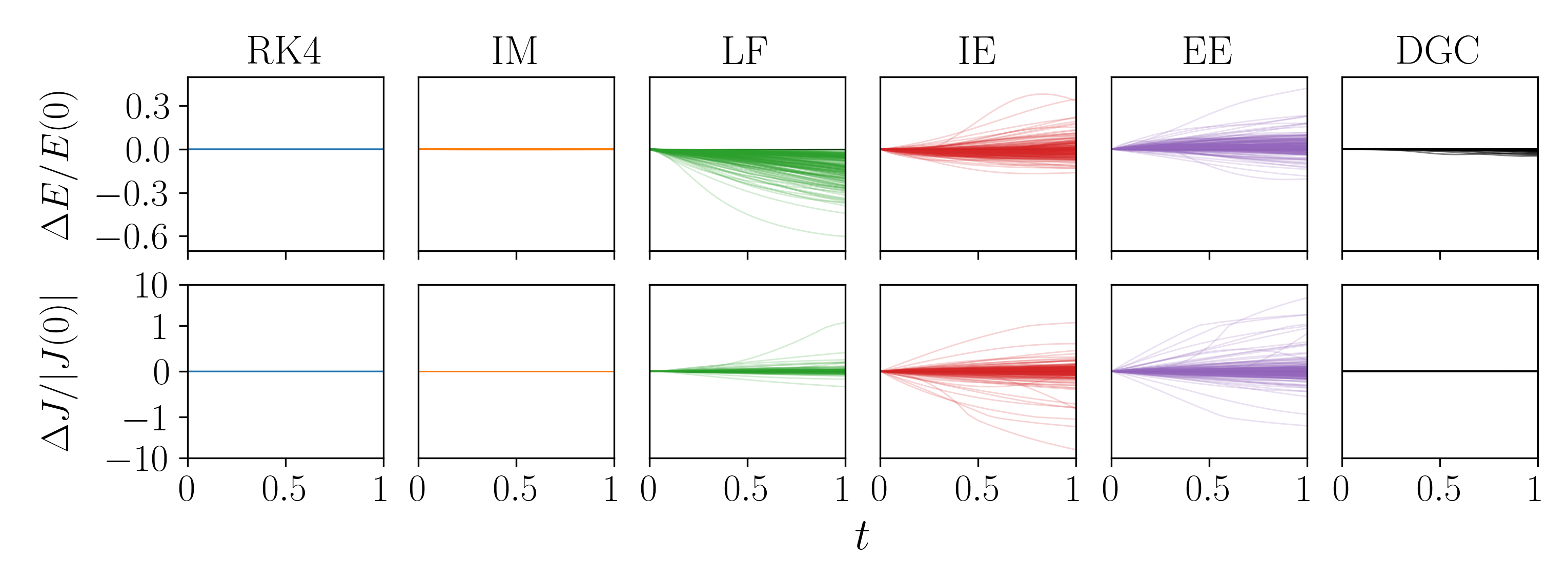}
  \caption{\textbf{Comparison of Time Integrators for Curves:} Mean largest relative drift of the energy (top left) and of the angular momentum (top right) against mean wall time per curve, and $\Delta E/E(0)$ (middle) and $\Delta J/|J(0)|$ (bottom) of every curve, for RK4 (\textcolor[HTML]{1F77B4}{blue}), implicit midpoint (IM, \textcolor[HTML]{FF7F0E}{orange}), leapfrog (LF, \textcolor[HTML]{2CA02C}{green}), implicit Euler (IE, \textcolor[HTML]{D62728}{red}), explicit Euler (EE, \textcolor[HTML]{9467BD}{purple}), and DGC (black).}
  \label{fig:integrators_energy}
\end{figure}

In the experiment of this section, we generate 200 closed curves that are all obtained by perturbing circles of random size and position with random smooth Fourier modes up to frequency~6, as well as initial velocities $h_0$ built from such modes alone. We then numerically compute the solutions of the corresponding IVPs with 20 time steps and under the second-order metric with weights $a_0=a_2=1$ and $a_1=0$. Since no ground truth solution is available in this case, we instead measure the conservation of the Riemannian energy $E(t)=G_{q(t)}(h(t),h(t))$ and of the angular momentum $J(t)$ of \eqref{eq:angular_mom_2D} along the computed trajectories. This is displayed in Figure~\ref{fig:integrators_energy}, where we also report the computational cost for each method.

\begin{figure}[h]
  \centering
  \includegraphics[width=0.43\textwidth]{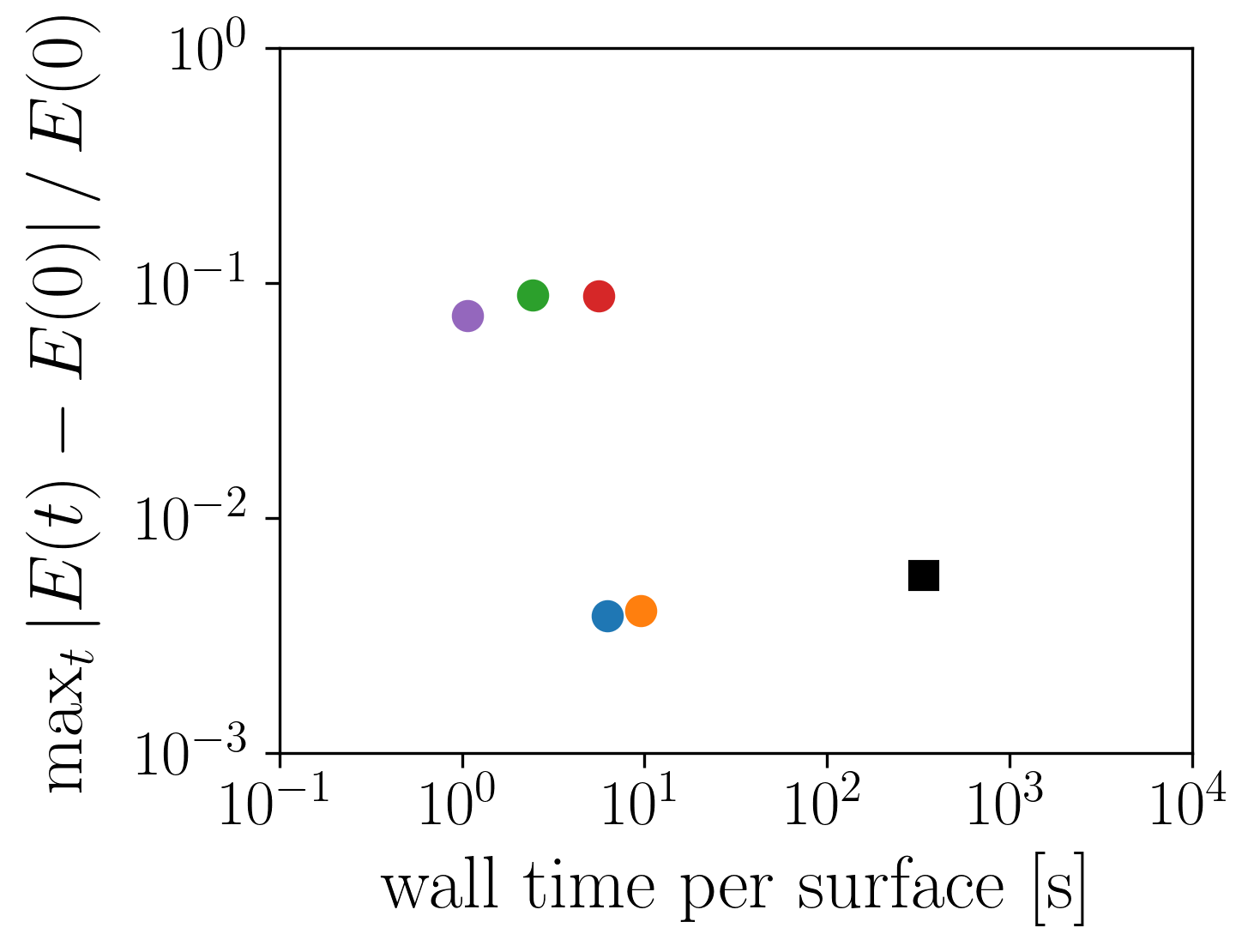}\hfill\\[6pt]
  \includegraphics[width=1.00\textwidth]{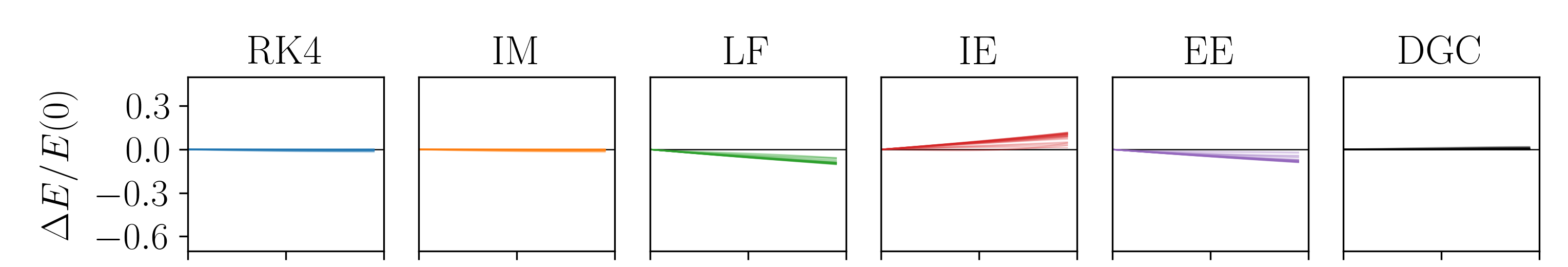}
  \caption{\textbf{Comparison of Time Integrators for Surfaces:} Mean largest relative drift of the energy (top) against mean wall time per surface, and $\Delta E/E(0)$ (bottom) of every curve, for RK4 (\textcolor[HTML]{1F77B4}{blue}), implicit midpoint (IM, \textcolor[HTML]{FF7F0E}{orange}), leapfrog (LF, \textcolor[HTML]{2CA02C}{green}), implicit Euler (IE, \textcolor[HTML]{D62728}{red}), explicit Euler (EE, \textcolor[HTML]{9467BD}{purple}), and the DGC approach of \cite{Hartman2023} (black).}
  \label{fig:integrators_surfaces_energy}
\end{figure}

The simulations for our proposed schemes use 100 vertices for each curve. We also compare the results to those obtained based on the discrete geodesic calculus (DGC) approach of~\cite{beutler2025discrete}, that relies on Fourier representations of curves (here using 12 Fourier modes). The plots in the lower row of Figure~\ref{fig:integrators_energy} display, for each curve, $\Delta E/E(0)$, with $\Delta E=E(t)-E(0)$, and $\Delta J / |J(0)|$, with $\Delta J=(J(t)-J(0))$.

As shown in Figure \ref{fig:integrators_energy} and \ref{fig:integrators_surfaces_energy}, RK4 provides the best energy preservation, followed by implicit midpoint and DGC, while the Euler methods and leapfrog exhibit substantially larger energy drift. Implicit midpoint achieves the best angular momentum preservation, followed by RK4 and DGC. We also point out that the linear momentum, not plotted here, is conserved up to round-off by all methods.

While explicit Euler and leapfrog are the cheapest methods, at $0.06$\,s and $0.12$\,s per curve, implicit midpoint requires $0.77$\,s and RK4 $0.26$\,s, which is still about $730$ times less than DGC at $191$\,s. Overall, these results show that RK4 offers the best balance between computational cost and conservation among the methods we tested. It is thus the default integration scheme we shall adopt in the experiments of the following sections.

\subsubsection{Scale-invariant metric}
\begin{figure}[h]
  \centering
  \includegraphics[width=0.43\textwidth]{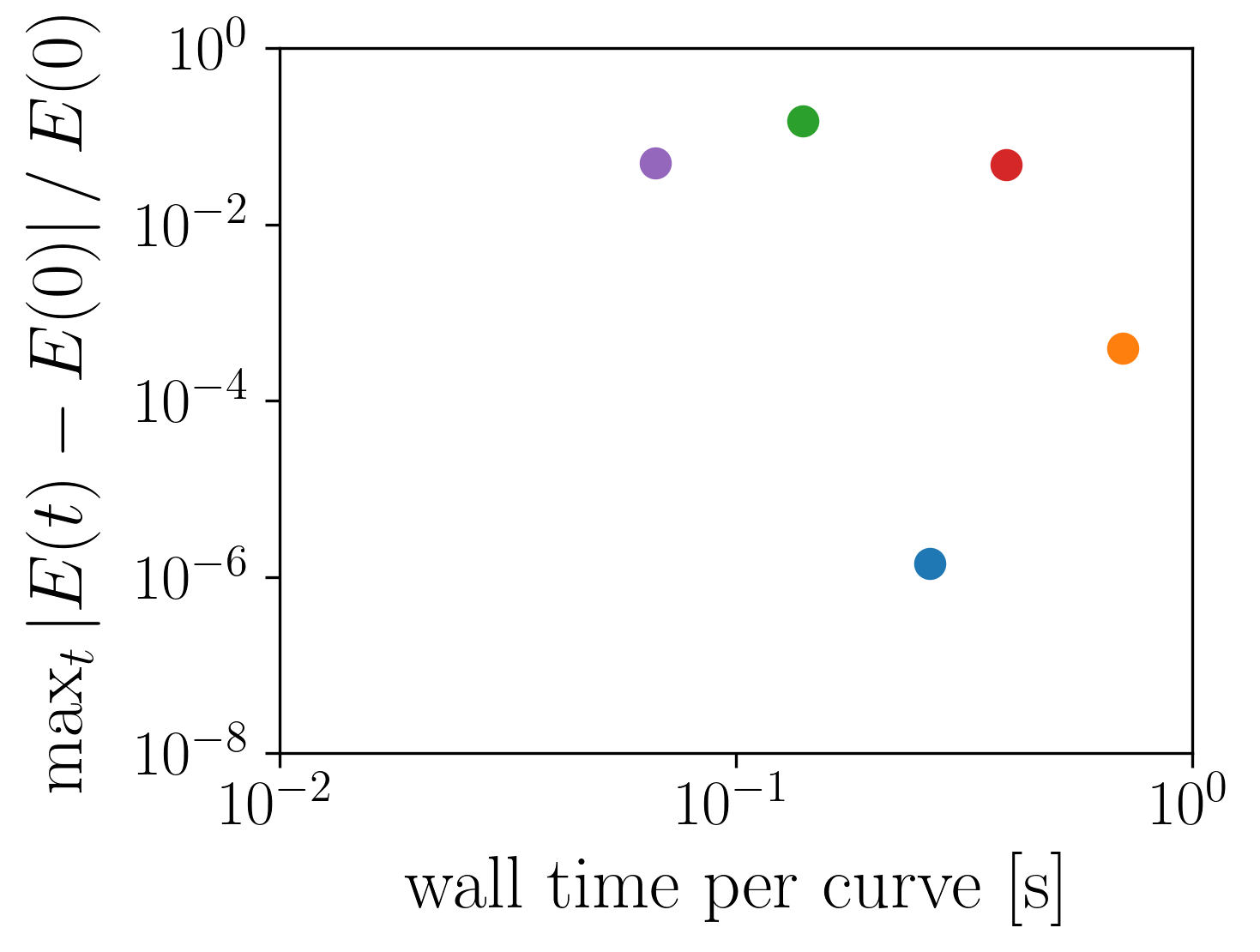}\hfill
  \includegraphics[width=0.43\textwidth]{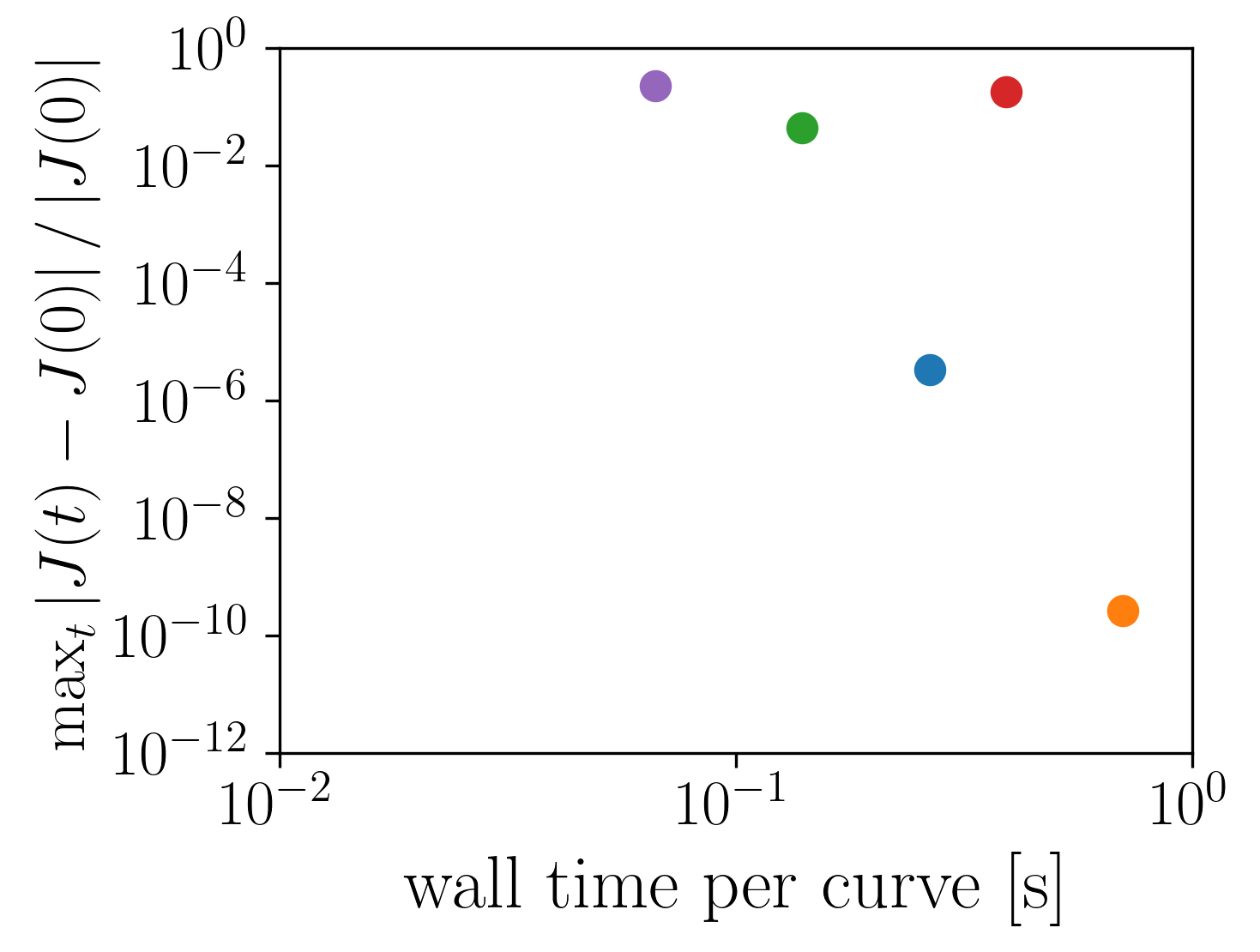}\\[6pt]
  \includegraphics[width=1.00\textwidth]{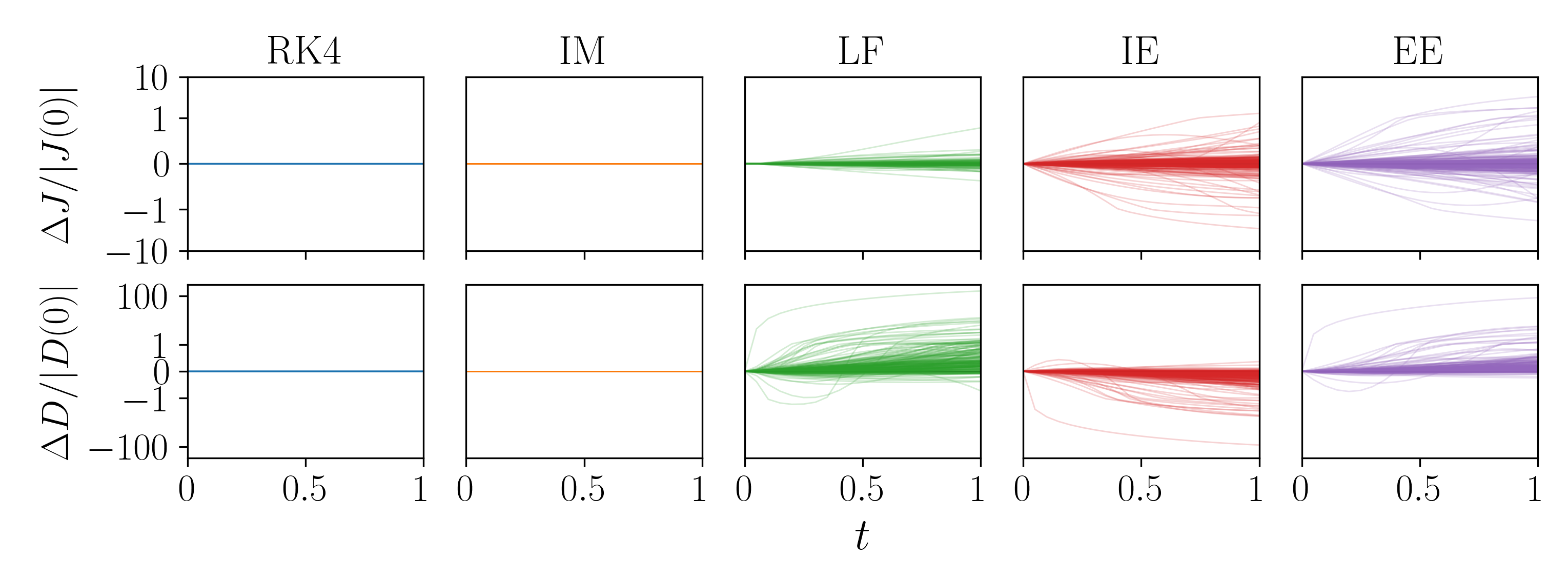}
  \caption{\textbf{Comparison of Time Integrators for the Scale-Invariant Metric:} As in Figure~\ref{fig:integrators_energy}, without DGC, and with $\Delta J/|J(0)|$ (middle) and $\Delta D/|D(0)|$ (bottom).}
  \label{fig:integrators_energy_SI}
\end{figure}

Lastly, we evaluate the preservation of the scaling momentum $D(t)$ of \eqref{eq:scaling_mom} along geodesics for the scale-invariant metric, with the same curves and settings as previously. In Figure~\ref{fig:integrators_energy_SI}, we also display the change $\Delta D/|D(0)|$, with $\Delta D=D(t)-D(0)$, of the scaling momentum $D(t)$ of \eqref{eq:scaling_mom}, which is now conserved as well.

In the top row, the drifts of the energy and of the angular momentum remain close to those of Figure \ref{fig:integrators_energy}. The linear momentum, which is not plotted, is again conserved up to round-off by all methods. In the lower rows, $\Delta J$ spreads in both directions for the Euler methods and leapfrog, whereas $\Delta D$ is mostly one-sided, ending positive for leapfrog and explicit Euler and negative for implicit Euler. The mean relative drift of the scaling momentum is smallest for implicit midpoint, followed by RK4, while the Euler methods and leapfrog exhibit substantially larger drifts.

RK4 is computationally less expensive than implicit midpoint and exhibits a substantially smaller mean energy drift, although implicit midpoint conserves the angular and scaling momenta better. \textit{As in the case of the standard metric, RK4 offers the best balance between computational cost and conservation.}

\subsection{Boundary value problem (BVP)}
\label{ssec:BVP_numerics}
Our next experiments concern solutions to the boundary value problem. First, we perform an ablation study where we compare the multi-step shooting solver of Algorithm~\ref{alg:BVP} with two simpler versions of it, both in terms of computational cost, endpoint error and energy preservation along the path. We then benchmark it against path straightening on pairs of curves and surfaces, and lastly study the dependency on mesh sampling and on the choice of  initialization.

\subsubsection{Comparison of BVP solvers}
\label{ssec:comp_bvp_solvers}
As ground truth, we use the 200 geodesics computed from the IVP experiment of Figure~\ref{fig:integrators_energy} with the RK4 integrator. Given the endpoints $q_0$ and $q_1$ of such a geodesic, each method computes a path $q(t_0),\dots,q(t_{20})$ at $t_k=k/20$.

\begin{figure}[h]
  \centering
  \includegraphics[width=0.48\textwidth]{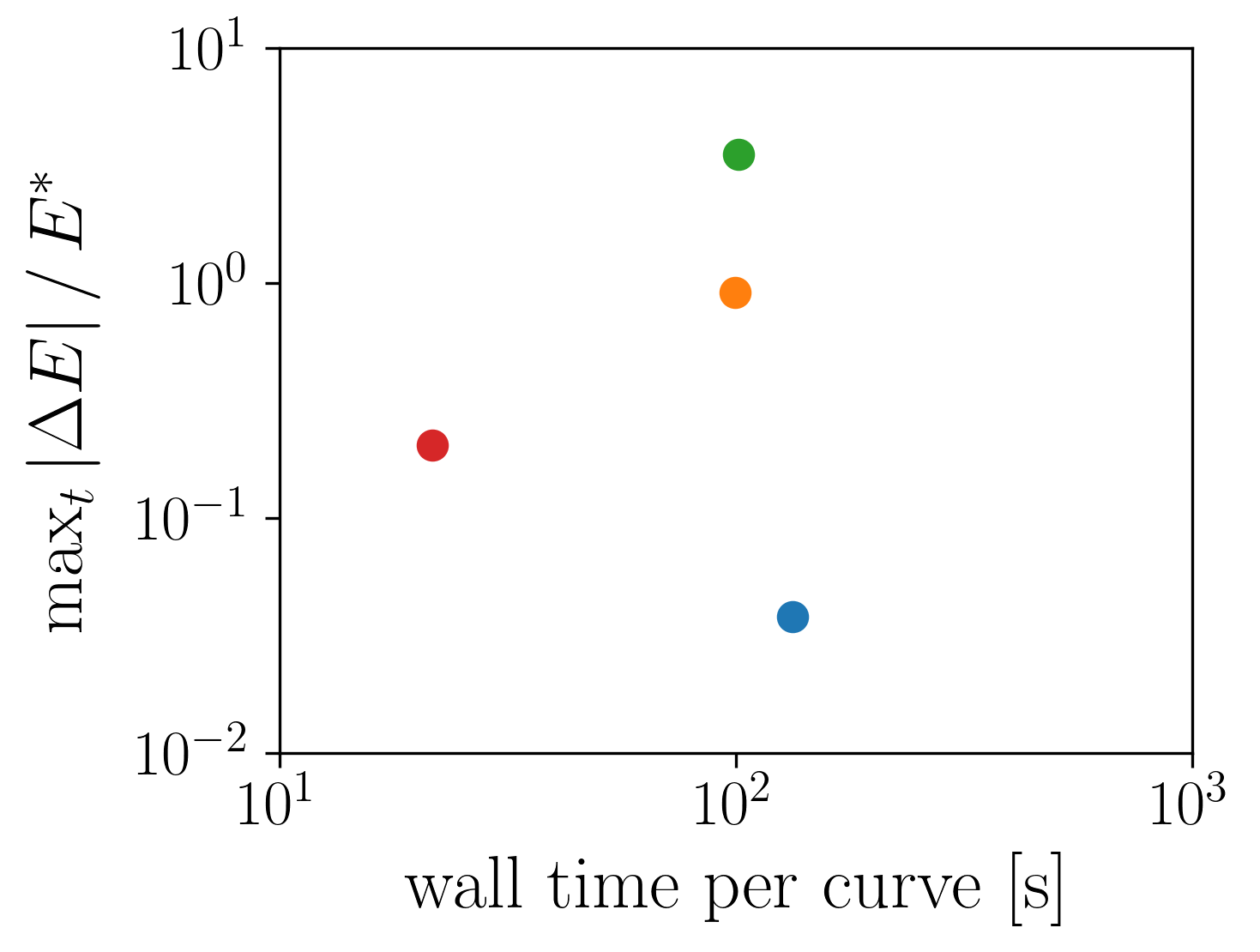}\hfill
  \includegraphics[width=0.48\textwidth]{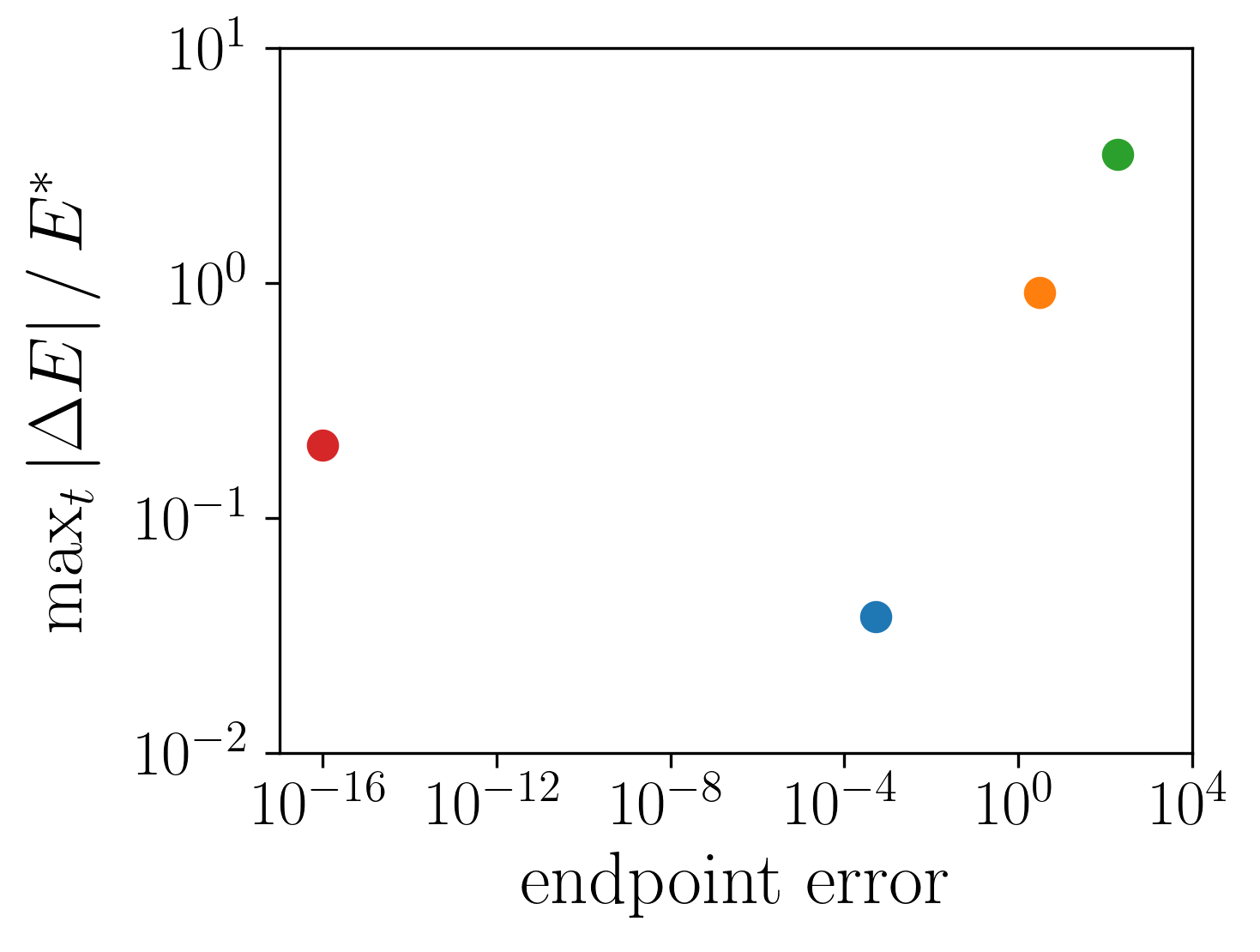}
  \caption{\textbf{Comparison of BVP Solvers:} Mean largest relative energy difference against mean wall time per curve (left) and mean endpoint error (right) for our solver (\textcolor[HTML]{1F77B4}{blue}), shooting with warm start only (WS, \textcolor[HTML]{FF7F0E}{orange}), direct shooting (DS, \textcolor[HTML]{2CA02C}{green}), and path straightening (PS, \textcolor[HTML]{D62728}{red}). PS, whose endpoint error is zero, is drawn at $10^{-16}$.}
  \label{fig:bvp_benchmark}
\end{figure}

Our solver corresponds to Algorithm~\ref{alg:BVP} with $K=5$, while warm start and direct shooting omit its intermediate stages, starting from the initialization \eqref{eq:initialization_p0} of the same path straightening and from $h=q_1-q_0$, respectively. Path straightening uses 20 time steps and is stopped after 500 L-BFGS iterations; it has not converged by then on any of the 10 curves we checked. All shooting methods produce their path with 20 implicit midpoint steps, our solver using 8, 12 and 16 steps at its intermediate stages, with tolerance $10^{-3}$. The fixed-point iteration stops once the relative endpoint error (the largest vertex distance to $q_1$ over the size of the curve) is below $10^{-5}$; if it stalls, Newton--Krylov runs until the largest entry of the endpoint residual is below $10^{-8}$.

On the left of Figure~\ref{fig:bvp_benchmark}, we show the largest relative energy difference $\max_t|\Delta E|/E^\ast$ against the wall time per curve, where $\Delta E=E(t)-E^\ast$ compares the energy $E(t_k)=G_{q(t_k)}(h_k,h_k)$ of the secant velocity $h_k=20\,(q(t_{k+1})-q(t_k))$ on each time interval with its value $E^\ast$ on the first time interval of the ground-truth geodesic. On the right, we plot it against the endpoint error, namely the mean distance between the vertices of $q(t_{20})$ and $q_1$. The energy difference is averaged over the first 80 curves (79 for direct shooting, leaving out one curve on which it exceeds $10^{6}$), and the wall time and the endpoint error over all 200.

Those results illustrate that the multi-step shooting approach leads to the smallest energy difference, $0.038$, which is close to that of the ground-truth geodesic itself ($0.039$). Its mean endpoint error is $5\cdot10^{-4}$ (and biased by one single sample which, if excluded, brings the error below $10^{-5}$ on the rest of the dataset). In contrast, shooting with warm start and direct shooting have an endpoint error above $10^{-3}$ on 36 and 48 of the 200 curves, respectively, which raises their mean endpoint errors to $3.1$ and $195$ and their mean energy differences to $0.92$ and $3.5$. Although path straightening reaches $q_1$ by construction, its energy stays above $E^\ast$ on every time interval of every curve, with an energy difference of $0.21$. Lastly, when it comes to computational times, path straightening is the cheapest method at $22$\,s per curve, compared with $100$\,s for warm start, $101$\,s for direct shooting, and $133$\,s for our proposed scheme.

In summary, despite being numerically fast, standard path-straightening leads to solutions which can be far from being true geodesics as they display important deviations in the energy evolution. Shooting methods, on the other hand, optimize within the set of geodesics but require careful initialization to reach the desired target, which the multi-step scheme we propose appears to achieve in practice.

\subsubsection{Qualitative comparison with path straightening on curves}
\begin{figure}[h]
  \centering
  \includegraphics[width=1.00\textwidth]{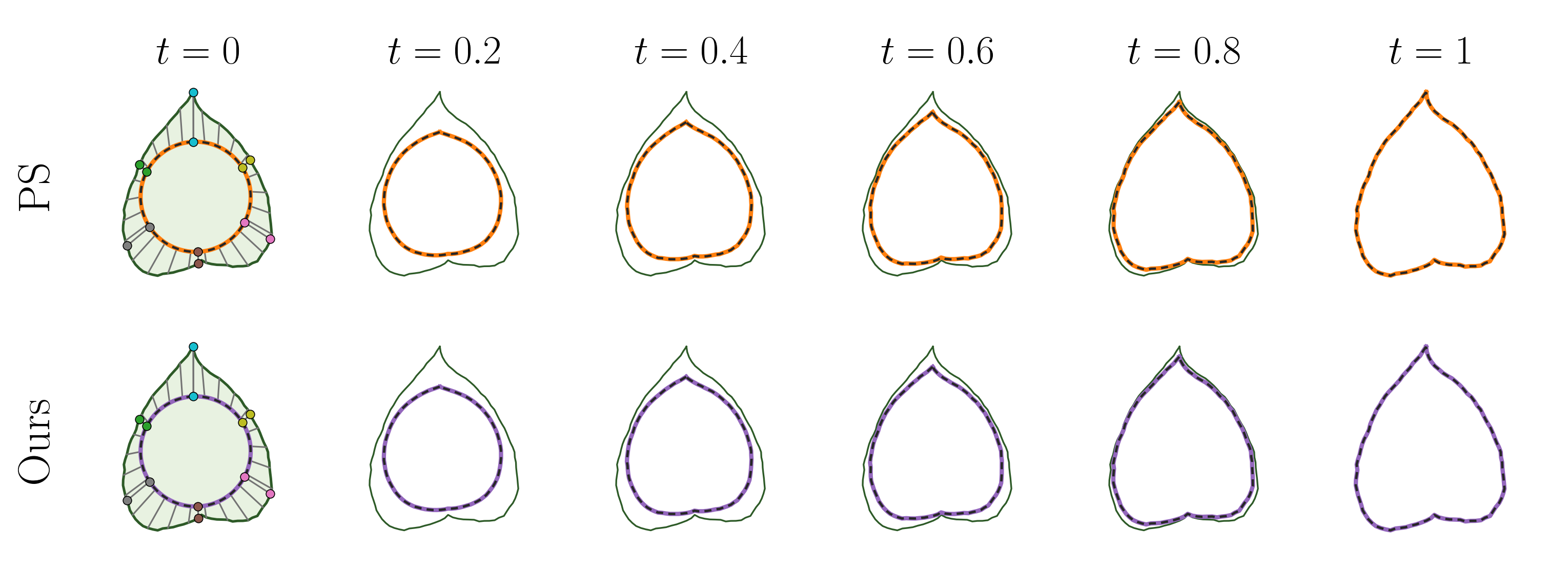}\\[6pt]
  \includegraphics[width=1.00\textwidth]{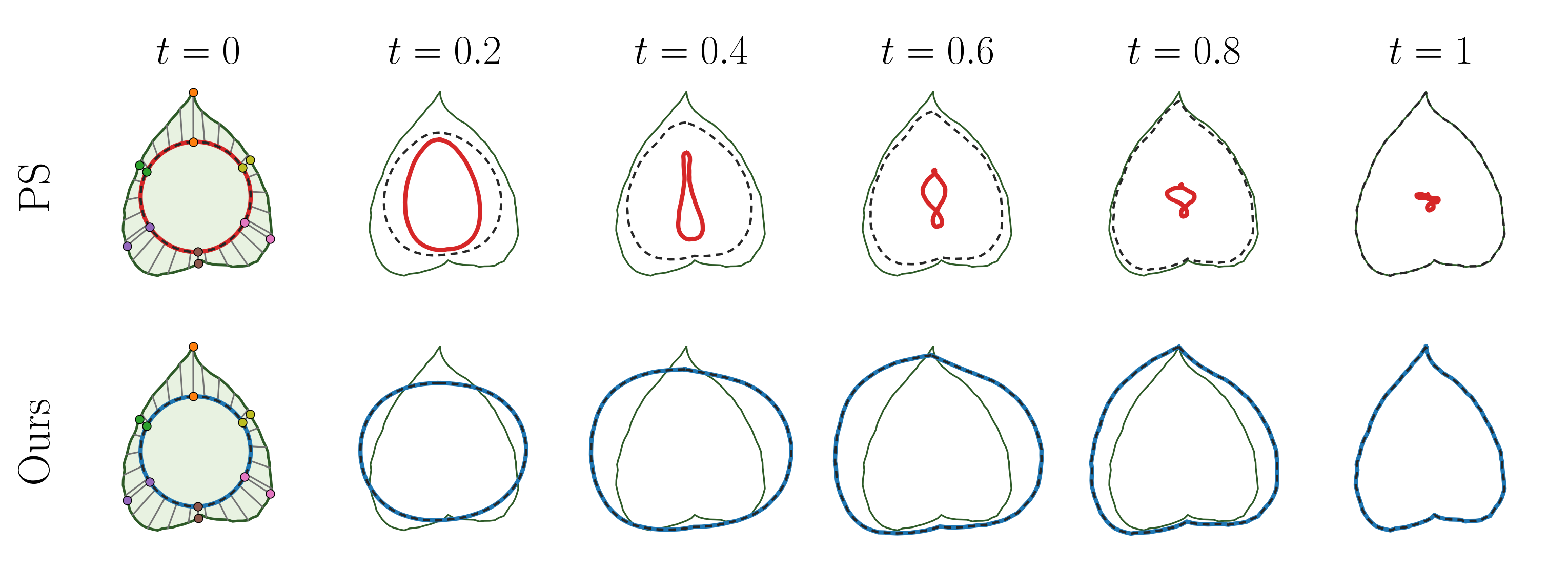}
  \caption{\textbf{Qualitative comparison with path straightening:} From a circle $q_0$ to the contour $q_1$ of a leaf (green; at $t=0$, gray segments join corresponding vertices and colored points mark six of these pairs), the IVP solution from the initial velocity of path straightening (PS) and of our solver at $t=0,0.2,\dots,1$, with the path of each method (dashed), for the first-order metric (top; PS \textcolor[HTML]{FF7F0E}{orange}, ours \textcolor[HTML]{9467BD}{purple}) and the second-order metric (bottom; PS \textcolor[HTML]{D62728}{red}, ours \textcolor[HTML]{1F77B4}{blue}).}
  \label{fig:bvp_leaf}
\end{figure}

As a second validation, we evaluate the consistency of the Riemannian exp and log maps resulting from the numerical solutions of the IVP and BVP respectively. This is particularly relevant for tasks such as parallel transport and geodesic regression that typically involve both of these maps. To illustrate it, we take as $q_1$ the contour of a leaf from the Flavia dataset~\cite{wu2007leaf} and as $q_0$ a circle of radius 1, both with $N=100$ vertices and in point-to-point correspondences. With all other settings being the same as in Section~\ref{ssec:comp_bvp_solvers}, Figure~\ref{fig:bvp_leaf} shows the IVP solution from $q_0$, with 20 implicit midpoint steps, for the initial vector $h_0^{\text{init}}$ of \eqref{eq:initialization_p0} given by the solution of path straightening versus for the $h_0$ computed by our BVP solver. The chosen metrics are here the first-order metric with $a_0=a_1=1$ and $a_2=0$ (top) and the second-order metric with $a_0=a_2=1$ and $a_1=0$ (bottom).

From the figure, we observe that for the first-order metric, shooting with the initial velocity computed by either the path-straightening or our method produces an IVP solution that closely follows the corresponding BVP solution and ends near $q_1$. However, for the second-order metric, the IVP solution obtained by shooting with the initial velocity computed by the path-straightening method deviates significantly from the corresponding BVP solution. The curve shrinks, develops self-intersections, and ends as a small curve near the center. In contrast, shooting with the initial velocity $h_0$ calculated by our solver yields an IVP solution that reaches $q_1$. \textit{Among all the methods outlined above, only our solver produces an initial velocity that leads to the target shape for both metrics.}

\subsubsection{Qualitative comparison with path straightening on surfaces}
\begin{figure}[h]
  \centering
  \includegraphics[width=1.00\textwidth]{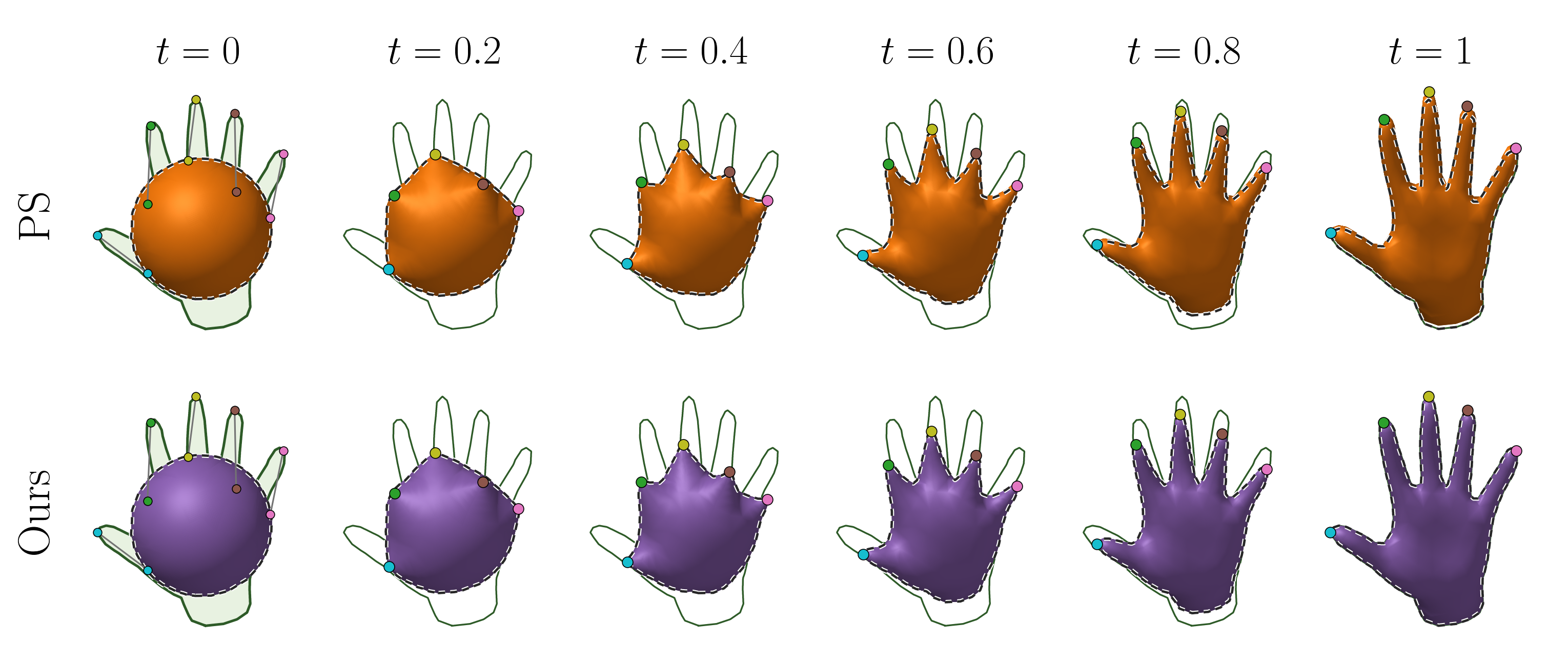}
  \includegraphics[width=1.00\textwidth]{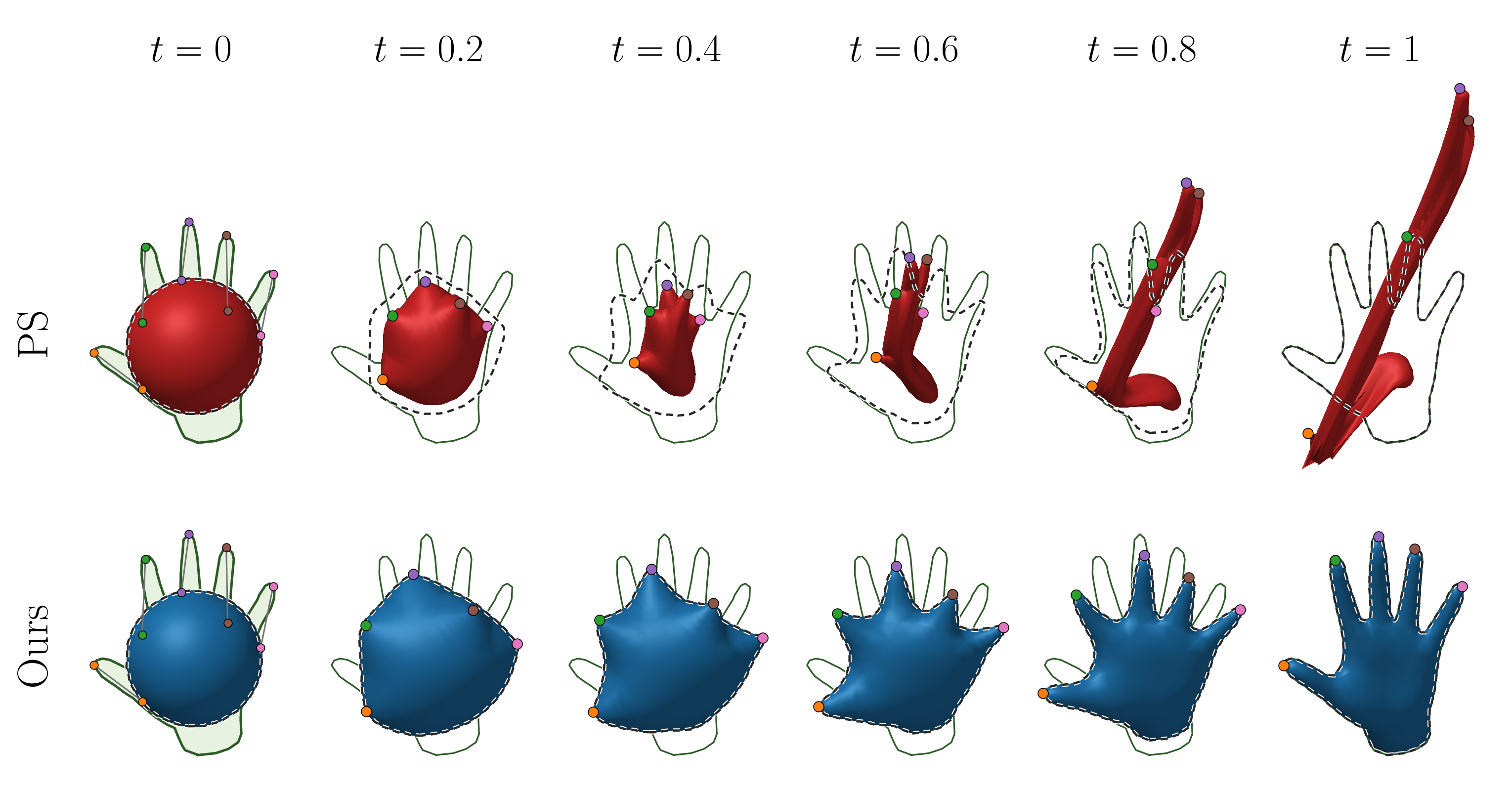}
  \caption{\textbf{Qualitative Comparison with Path Straightening on Surfaces:} From a sphere $q_0$ to a hand $q_1$ (green outline; at $t=0$, gray segments join five fingertips of $q_1$ to the corresponding vertices of $q_0$, marked by colored points), the IVP solution from the initial velocity of path straightening (PS) and of our solver at $t=0,0.2,\dots,1$, with the path of each method (dashed), for the first-order metric (top; PS \textcolor[HTML]{FF7F0E}{orange}, ours \textcolor[HTML]{9467BD}{purple}) and the second-order metric (bottom; PS \textcolor[HTML]{D62728}{red}, ours \textcolor[HTML]{1F77B4}{blue}).}
  \label{fig:bvp_hand}
\end{figure}

We now extend the above comparison to surfaces. We take for $q_1$ a hand mesh~\cite{handmesh} adapted from the SMPL body model~\cite{loper2015smpl} and for $q_0$ the unit sphere, both with $N=396$ vertices and in point-to-point correspondence. All settings are the same as in Figure~\ref{fig:bvp_leaf}. Figure~\ref{fig:bvp_hand} shows the IVP solutions from $q_0$ for the initialization $h_0^{\text{init}}$ of \eqref{eq:initialization_p0} given by the path obtained from path straightening and for the $h_0$ computed by our solver, for both the first-order metric (top) and the second-order metric (bottom).

As in the case of curves, we observe that for the first-order metric, shooting with the initial velocity computed by either method (path straightening or our method) yields an IVP solution that closely follows the corresponding BVP solution and ends near $q_1$. However, for the second-order metric, the IVP solution obtained from the initial velocity computed by the path-straightening method does not follow the corresponding BVP solution. The sphere shrinks and then stretches into a long, folded tube far beyond the hand. In contrast, shooting with the initial velocity $h_0$ computed by our solver gives an IVP solution that reaches $q_1$. \textit{These results further illustrate the consistency of the numerical Riemannian exp and log maps obtained with our solver for metrics of both orders.}

\subsection{Parallel transport (PT)}
\label{ssec:PT_experiments}
In this section, we test the two ladder schemes of Section~\ref{ssec:PT_numerics}. Unless stated otherwise, the reference geodesic $q$ is obtained with Algorithm~\ref{alg:IVP} using the implicit midpoint scheme, and the intermediate shapes $q_i$ of the ladder are time samples of $q$. Every BVP involved in either scheme is solved using Algorithm~\ref{alg:BVP} with $K=5$ (curves) and $K=2$ (surfaces). For curve experiments, we take $q_0$ to be a circle with $N=64$ vertices, $h_0$ and $k_0$ are random vector fields on $q_0$, and choose a second order metric with parameters $a_0=a_1=a_2=1$. For surfaces, $q_0$ is an icosphere with $N=162$ vertices, and the metric parameters are $a_0=a_2=1$ and $a_1=0$. Also, as in Section~\ref{ssec:IVP_experiments}, we use the shortcut notation $\|\cdot\|$ to denote the norm induced by the metric $G$ at the shape on which the vector field lies.

\begin{figure}[h]
  \centering
  \includegraphics[width=\textwidth]{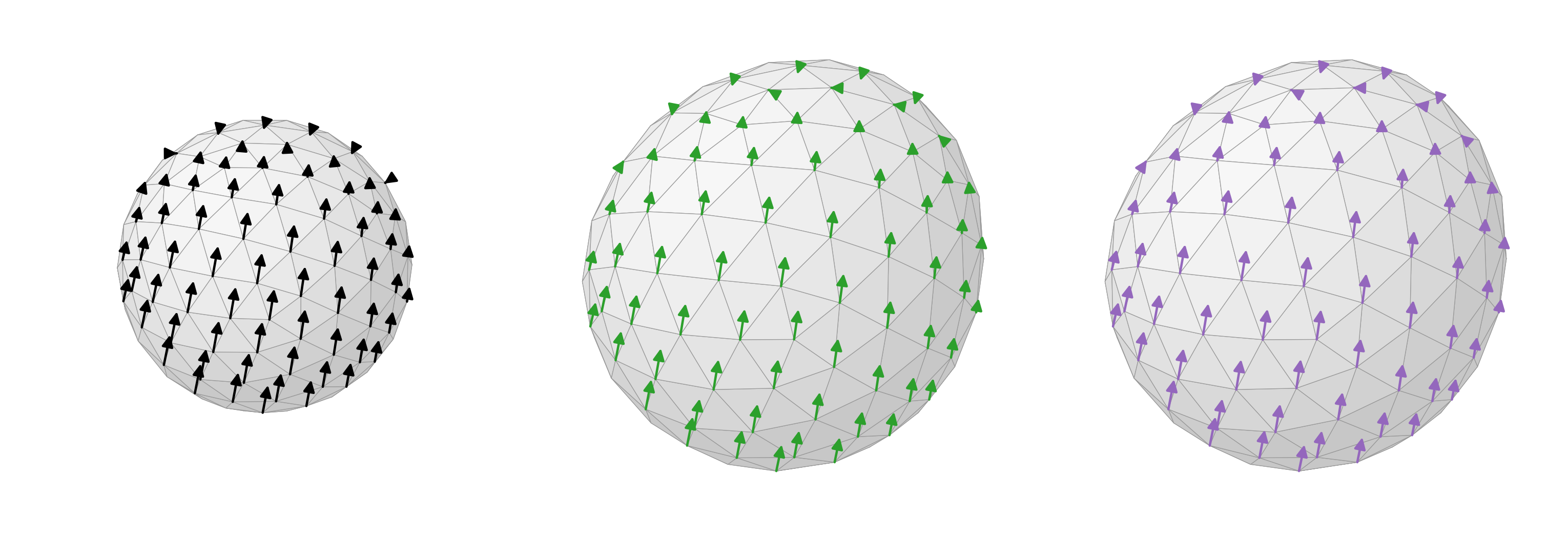}
  \caption{\textbf{Transported Field on a Surface:} The field $k_0$ (black) on $q_0$ (left) and its transport to $q(1)$ with $M=128$ rungs via the pole ladder (\textcolor[HTML]{2CA02C}{green}, middle) and the Schild's ladder (\textcolor[HTML]{9467BD}{purple}, right) schemes.}
  \label{fig:pt-field}
\end{figure}

We start by displaying, in Figure~\ref{fig:pt-field}, a qualitative result of parallel transport of a vector field from one surface to another. This is done with both schemes and using $M=128$ rungs in the ladders. In this example, both methods lead to very similar solutions. In the following, we examine the differences between them more closely as well as quantitatively.

\subsubsection{Pole ladder versus Schild's ladder: convergence}
In the absence of closed form solutions for parallel transport, we first compare the output $k_M$ of each ladder scheme for $M=2,\dots,64$ with the solution obtained for $M=128$.

\begin{figure}[h]
  \centering
  \includegraphics[width=0.48\textwidth]{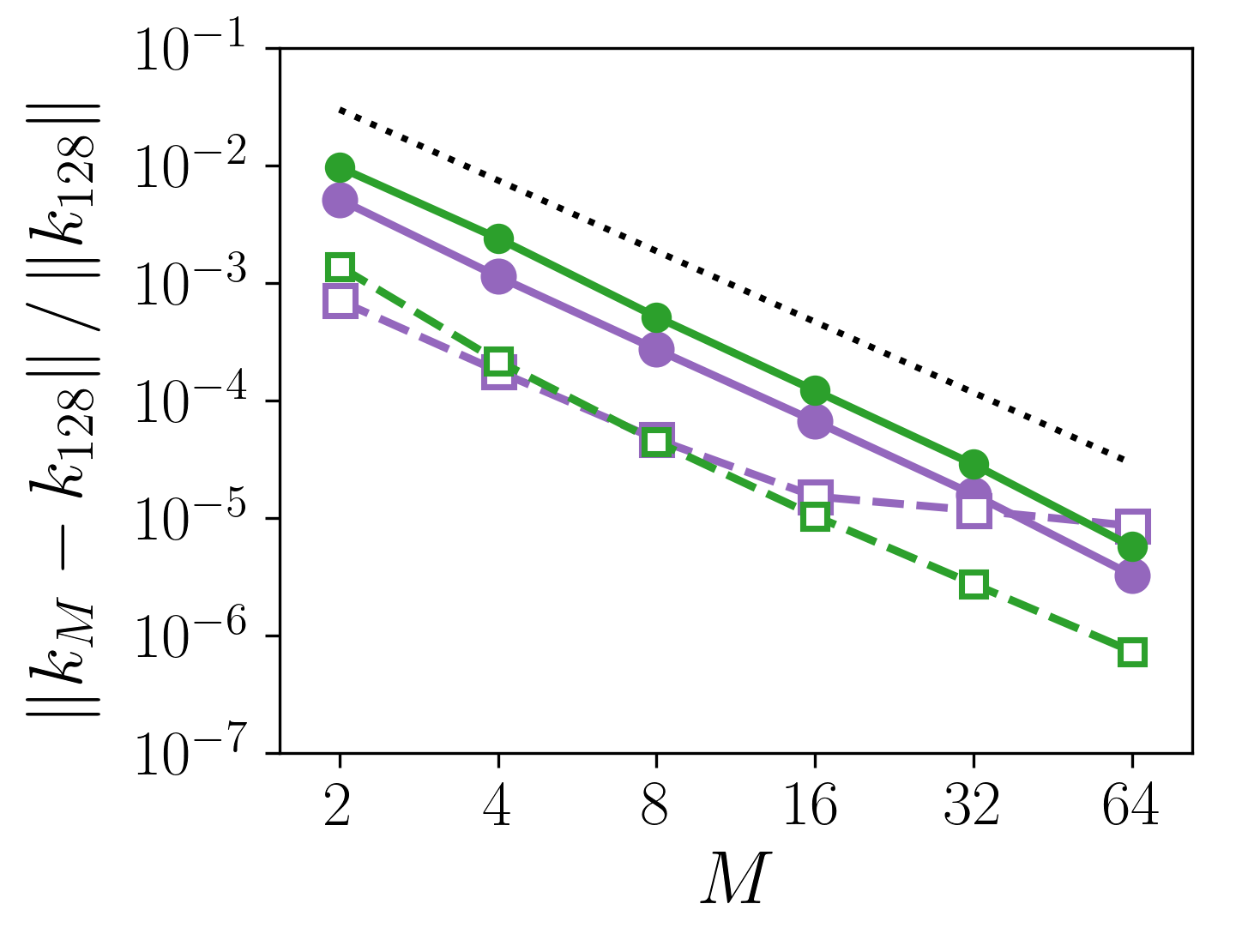}\hfill
  \includegraphics[width=0.48\textwidth]{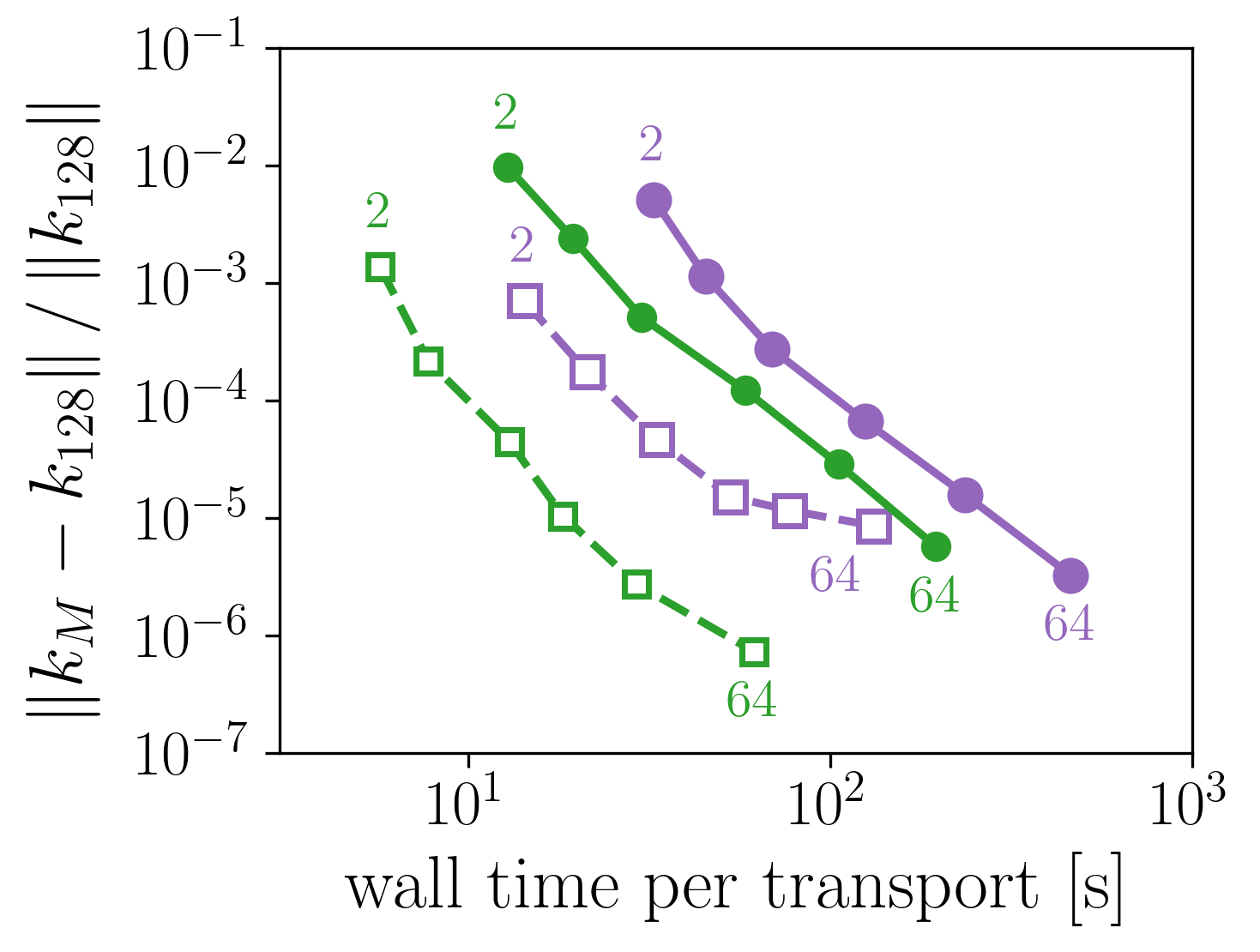}
  \caption{\textbf{Pole Ladder versus Schild's Ladder:} $\|k_M-k_{128}\|/\|k_{128}\|$ for the pole ladder (\textcolor[HTML]{2CA02C}{green}) and Schild's ladder (\textcolor[HTML]{9467BD}{purple}), on curves (solid, circles) and surfaces (dashed, squares), versus $M$ (left) and versus the wall time per transport, with the first and last points labeled by $M$ (right). Black dotted line: slope $-2$.}
  \label{fig:pt-error}
\end{figure}

Figure~\ref{fig:pt-error} displays the relative errors $\|k_M-k_{128}\|/\|k_{128}\|$ for both curves and surfaces. For curves, the errors of both the Schild's and pole ladder algorithms decrease at a quadratic rate with respect to $M$. On surfaces, the two errors are similar from $M=4$ to $M=16$, after which the error of Schild's ladder appears to level off. Moreover, the pole ladder scheme takes less than half of the wall time of Schild's ladder for the same number of rungs $M$.

\begin{remark}
It should be noted, however, that the output of the two methods with $M=128$ do not coincide ($3.4\%$ relative difference on curves, $0.13\%$ on surfaces) meaning that the two ladders converge to different limits. It also appears that those almost only differ in their direction. This is consistent with the theoretical result of~\cite[Theorem~1]{guigui2022numerical}. Without specific scaling of $k_0$, the leading error term of each segment of Schild's ladder, which is quadratic in the transported vector, adds up to a bias that does not vanish as $M$ grows, whereas the corresponding terms of the pole ladder are cubic in $M$ and involve the covariant derivative of the curvature~\cite[Theorem~3]{guigui2022numerical}. For small $k_0$, we therefore expect the limit of the pole ladder to be the closer one to parallel transport.
\end{remark}

\subsubsection{Norm drift, angle drift and back-and-forth consistency comparisons}
To further evaluate the quality of the two approaches, we next examine their forward-backward consistency and how well conserved quantities are being preserved. Indeed, along a geodesic, parallel transport should preserve the norm of $k$, as well as the angle:
\[
\theta=\arccos\frac{G_q(k,\dot q)}{\sqrt{G_q(k,k)\,G_q(\dot q,\dot q)}}
\]
between the transported vector $k$ and $\dot q$. Furthermore, transporting the terminal vector field $k_M$ back to $q(0)$ along the time-reversed geodesic should equal $k_0$.

\begin{figure}[h]
  \centering
  \includegraphics[width=0.48\textwidth]{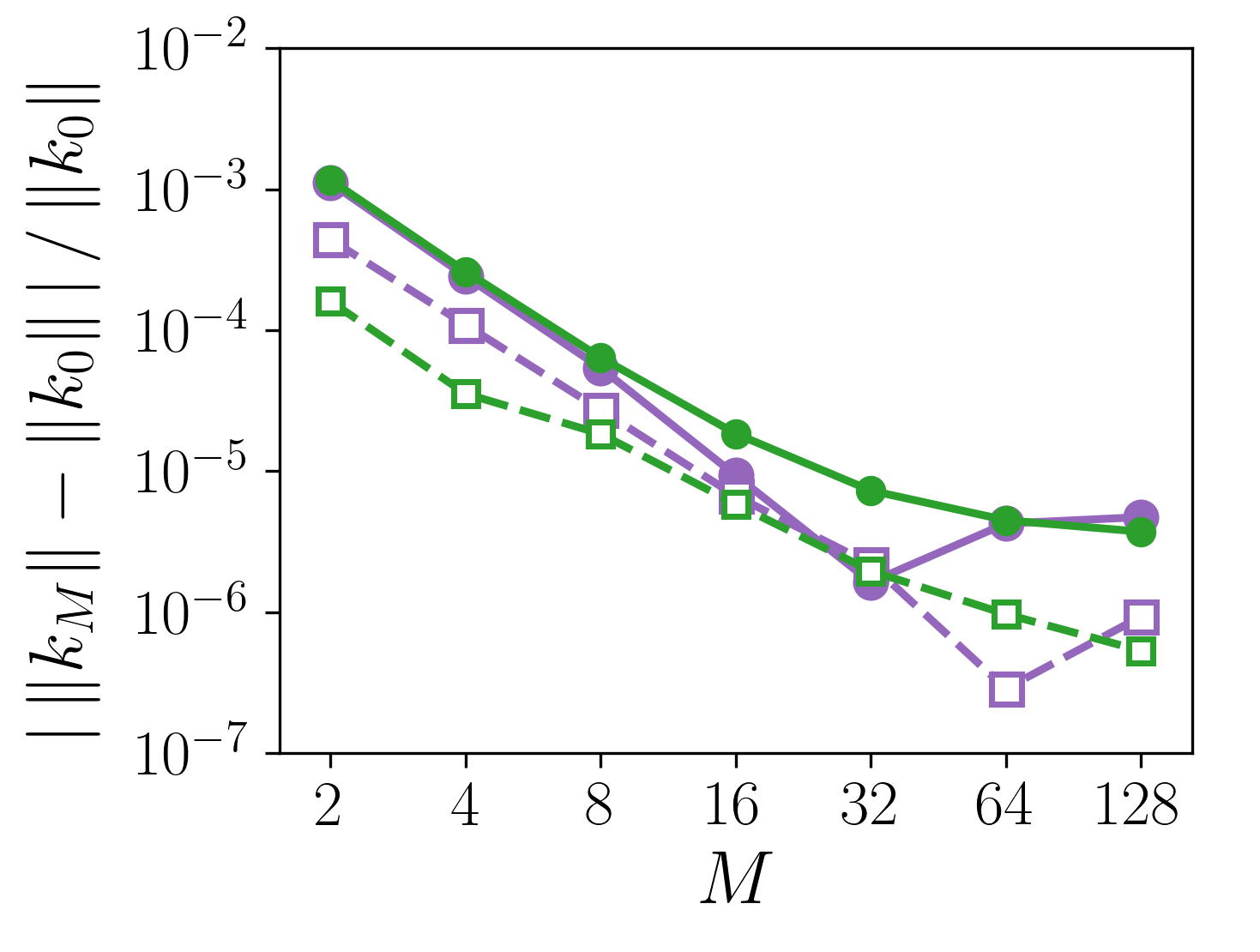}\hfill
  \includegraphics[width=0.48\textwidth]{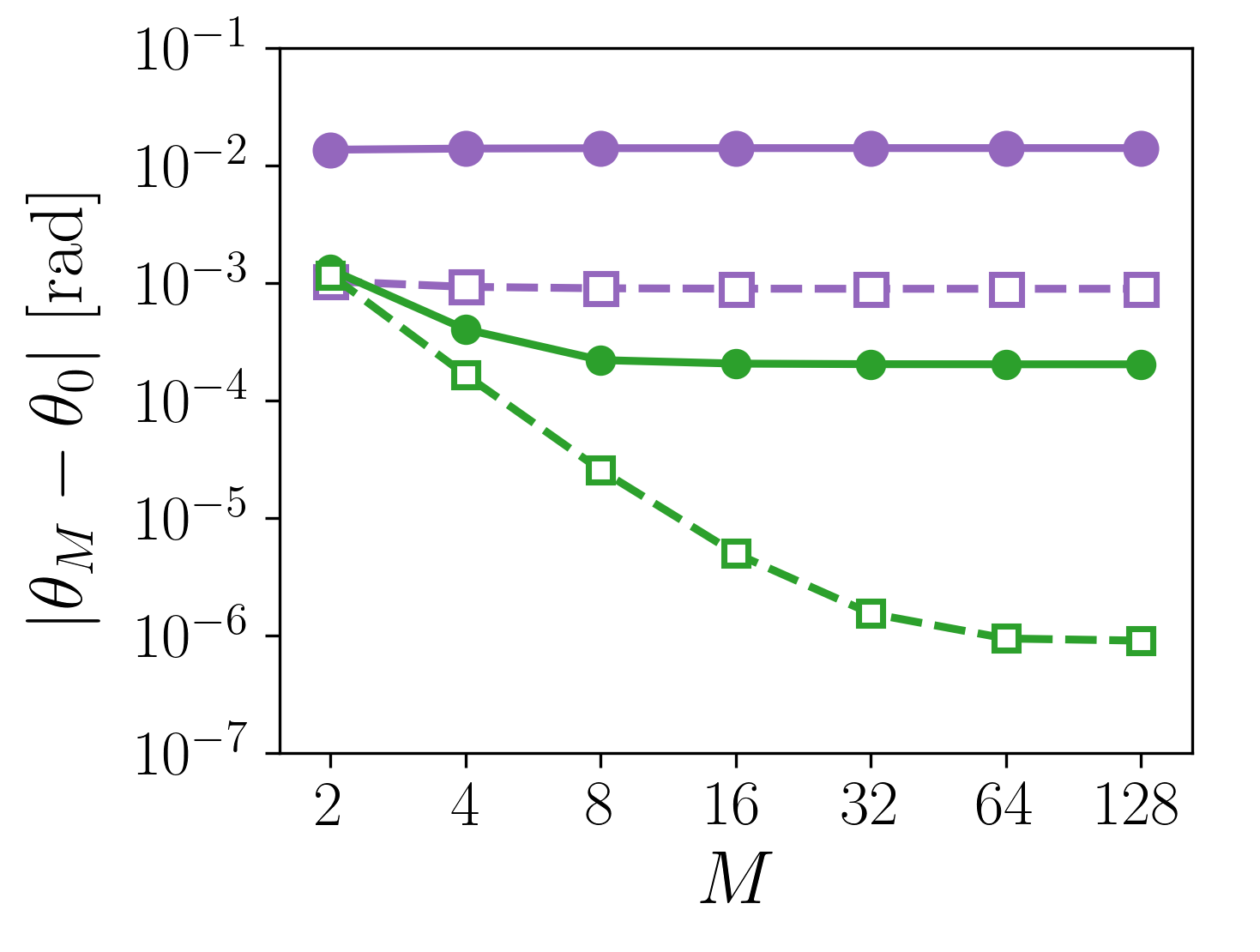}
  \caption{\textbf{Norm and Angle Drift:} $\bigl|\|k_M\|-\|k_0\|\bigr|/\|k_0\|$ (left) and $|\theta_M-\theta_0|$, with $\theta_0$ the angle between $k_0$ and $\dot q(0)$ and $\theta_M$ the angle between $k_M$ and $\dot q(1)$ (right), for the pole ladder (\textcolor[HTML]{2CA02C}{green}) and Schild's ladder (\textcolor[HTML]{9467BD}{purple}), on curves (solid, circles) and surfaces (dashed, squares).}
  \label{fig:pt-drift}
\end{figure}

For both methods, we find agreement up to good precision of the successive forward and backward parallel transport with the initial vector field $k_0$. Figure~\ref{fig:pt-drift} shows the norm drift and the angle drift of both ladders for the runs of Figure~\ref{fig:pt-error}, including those with $M=128$. The norm drift of both ladders becomes very small as $M$ grows. In contrast, we observe that the angle drift of Schild's ladder barely changes with $M$ while it tends to also level off with the pole ladder scheme, albeit at much lower values. This points again to the better performance of the pole ladder scheme for parallel transport, at least in the case of Riemannian manifolds of curves and surfaces spaces with Sobolev metrics.

\subsubsection{Comparison with \cite{beutler2025discrete}}
At last, we empirically compare our approach to the related work~\cite{beutler2025discrete}, in which authors also consider the Schild's ladder scheme but based on the discrete geodesic calculus versions of the log and exp maps for planar curves (represented via Fourier modes). We benchmark it against our implementations of Schild's and pole ladder on two randomly perturbed circles, with $a_0=a_2=1$, $a_1=0$ and $M=4$; as in the previous paragraphs, the reference geodesic $q$ is computed by Algorithm~\ref{alg:BVP} between these curves with $12$ time steps.

\begin{figure}
  \centering
  \includegraphics[width=\textwidth]{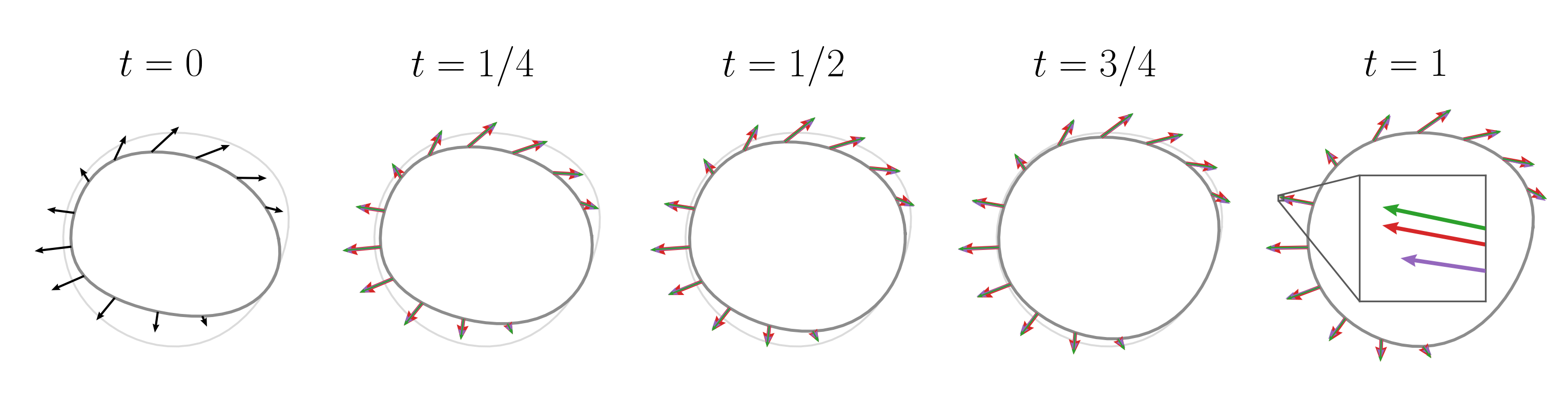}\\[6pt]
  \includegraphics[width=0.48\textwidth]{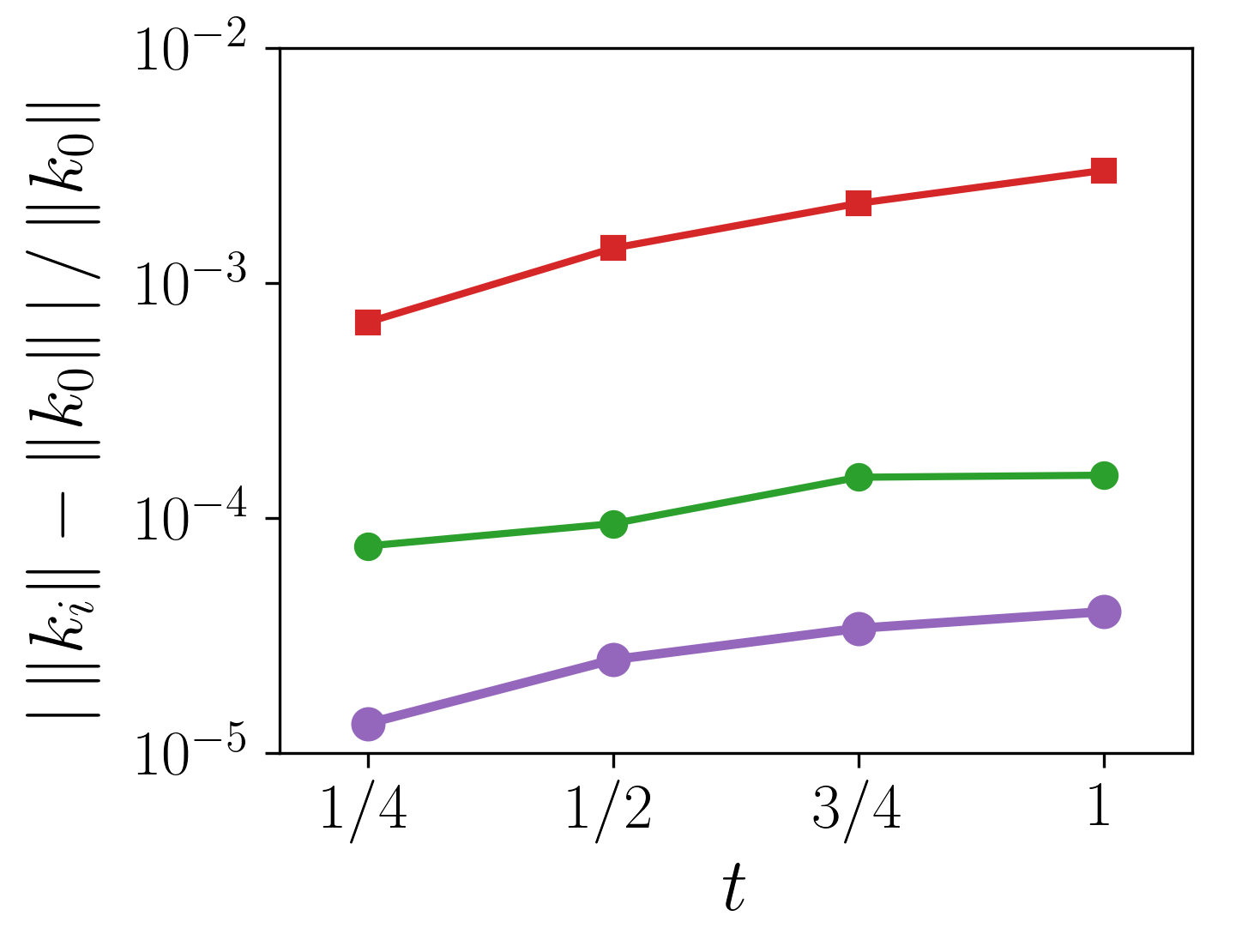}\hfill
  \includegraphics[width=0.48\textwidth]{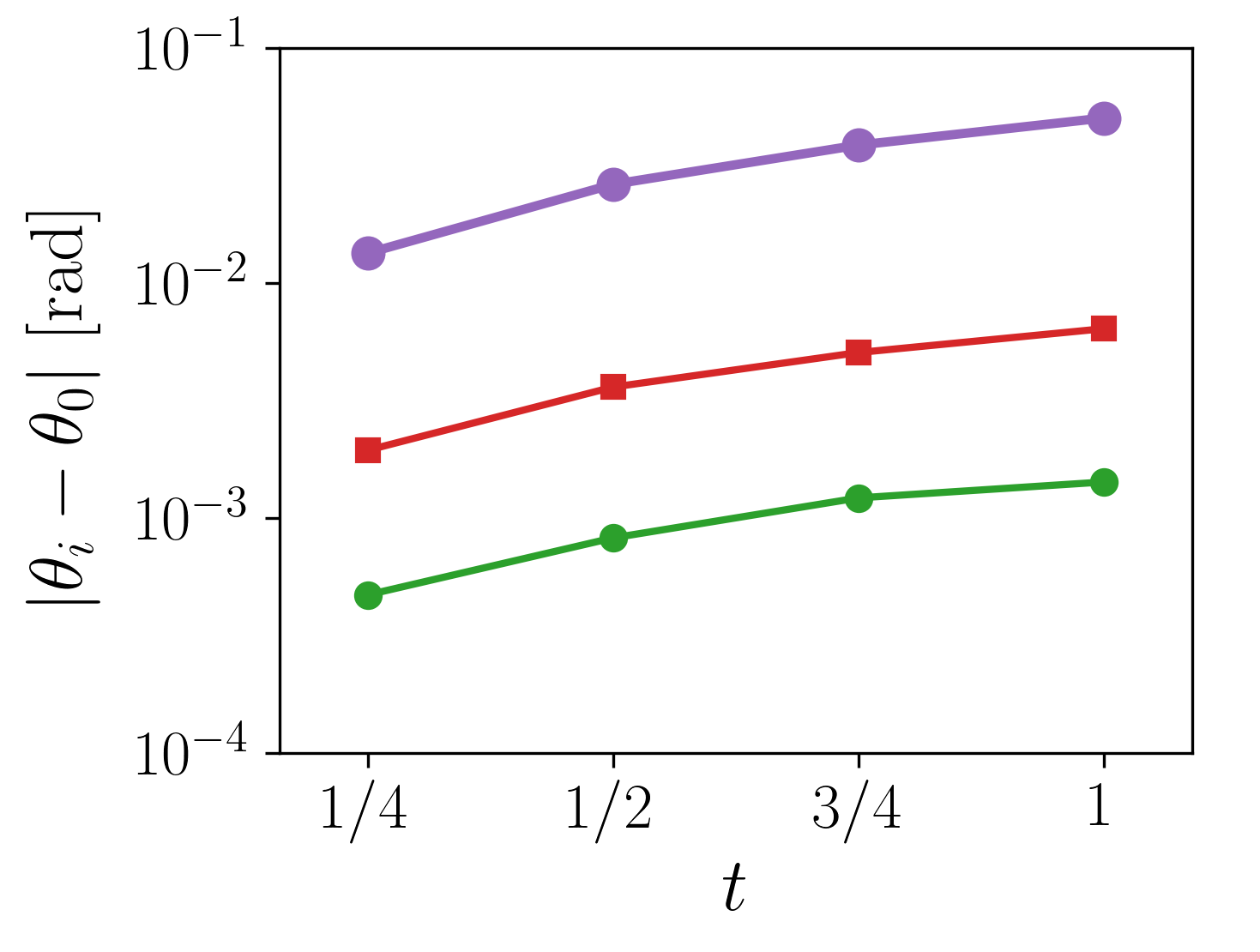}
  \caption{\textbf{Schild's ladder scheme of \cite{beutler2025discrete} vs ours:} Transport of $k_0$ along $q$ by the Schild's ladder approach of \cite{beutler2025discrete} (\textcolor[HTML]{D62728}{red}), our Schild's ladder (\textcolor[HTML]{9467BD}{purple}) and our pole ladder (\textcolor[HTML]{2CA02C}{green}). Top: the shapes $q_i$ (gray) at $t=i/M$ with $k_0$ (black) and the transported vector fields $k_i$ (plotted for every fourth vertex). The light gray curve is $q(1)$, and the inset magnifies the tips of the three arrows at one vertex. Bottom: $\bigl|\|k_i\|-\|k_0\|\bigr|/\|k_0\|$ (left) and $|\theta_i-\theta_0|$, with $\theta_i$ the angle between $k_i$ and $\dot q(i/M)$ (right), in our metric.}
  \label{fig:pt-matlab}
\end{figure}

As can be observed in Figure~\ref{fig:pt-matlab}, all three methods lead to qualitatively comparable results but still show small differences when zooming in. They differ quantitatively by several percents in the considered metric. While the DGC based approach of~\cite{beutler2025discrete} is three to four times faster (only 8 Fourier modes are needed in this example leading to small optimization problems), its norm drift is the largest of the three and it also displays slightly larger angular drift compared to the proposed pole ladder scheme.

\newpage

\section{Conclusion} \label{sec:conclusion}
In this work, we have introduced a numerical framework for computing the geodesic paths in curve and surface spaces equipped with the general family of invariant Sobolev Riemannian metrics. Our approach relies on the Hamiltonian shooting equations for which we propose a direct discretization on polygonal/triangular meshes. The resulting initial value problem for the exponential map is then solved via numerical ODE integrators, exhibiting better conservation of energy and momenta than discrete geodesic calculus approaches introduced in previous works~\cite{beutler2025discrete, Hartman2023}, and at a decreased computational cost. We then built upon this IVP solver to derive a multi-step shooting approach for the geodesic boundary value problem associated to the Riemannian log map. Despite its higher computational footprint, we showed that it leads to greater robustness and stability than path straightening schemes, while ensuring numerical consistency between the exponential and logarithm maps. On the mathematical side, although Section \ref{ssec:discr_Sobolev} establishes some approximation properties for the energy discretization on which we rely, more work is needed to obtain stronger consistency results between discrete and continuous models, in particular for higher order metrics.

Together, these IVP and BVP schemes can serve as the numerical foundation for generating and implementing more advanced statistical shape analysis tools based on the Sobolev Riemannian metric framework. The example of parallel transport considered in Section \ref{ssec:PT_experiments} gives a preview of such possibilities, that we aim to explore further in future work. We want to stress that the entire paper is focused on parametrized curves and surfaces but it should be noted that one can technically adapt our shooting scheme to compute geodesics between unparametrized shapes as well, with one simple way being to replace the pointwise $L^2$ loss function in \eqref{eq:simple_shooting} by the type of parametrization-blind losses considered in e.g. \cite{bauer2019relaxed,Hartman2023}.

\newpage
\appendix
\section{Proof of Proposition \ref{prop:geod_circles}}
\label{sec:appendix_prop1}
First, using the rotation-invariance of the metrics $G^n$ and $\widetilde{G}^n$ together with the rotational symmetry of the initial and final conditions, it follows that the geodesic should take the form $q(t,\theta) = (r(t)\cos(\theta), r(t) \sin(\theta))$ for some function $r:[0,1] \rightarrow \R_+$ (see e.g. \cite{Bauer2011} Section 9.5). Using this ansatz for the solution, we can then specify the Euler-Lagrange equations that $r(t)$ must satisfy in each case.

Starting with the standard metric $G^n$, we first point that $q(t) = -r(t) \mathbf{n}$ and thus $h(t) \doteq \partial_t q(t) = -\dot{r}(t) \mathbf{n}$, where $\mathbf{n}$ is again the inward unit normal vector field to the circle $q(t)$. Using the classical Frenet-Serret formulas, we have $D_s \mathbf{n} = -\kappa(q(t)) \mathbf{v}$ and $D_s \mathbf{v} = \kappa(q(t)) \mathbf{n}$ with $\kappa(q)$ being the curvature. Since $q(t)$ is a circle of radius $r(t)$, $\kappa(q(t)) = 1/r(t)$ and by a simple recursion, one gets for all $j \in \mathbb{N}$:
\begin{equation*}
    D_s^{2j} h(t) = (-1)^{j+1} \frac{\dot{r}(t)}{r(t)^{2j}}\mathbf{n}, \ \ D_s^{2j+1} h(t) = (-1)^{j} \frac{\dot{r}(t)}{r(t)^{2j+1}}\mathbf{v}.
\end{equation*}
Therefore, for any $i \in \mathbb{N}$, $\langle D_s^i h(t) , D_s^i h(t) \rangle = \dot{r}(t)^2 r(t)^{-2i}$ from which we deduce that the energy of the path $t \mapsto q(t)$ can be expressed as:
\begin{equation*}
    E(r) = 2\pi \int_0^1 \sum_{i=0}^n a_i \dot{r}(t)^2 r(t)^{1-2i} dt
\end{equation*}
Introducing the Lagrangian $L(r,\dot{r}) = \sum_{i=0}^{n} a_i \dot{r}^2 r^{1-2i}$, a minimizer of $E(r)$ with respect to the path $t \mapsto r(t)$ should satisfy the following Euler-Lagrange equations:
\begin{align*}
    0 &= \frac{\partial L}{\partial r}(r(t), \dot{r}(t)) - \frac{d}{dt}\left(\frac{\partial L}{\partial \dot{r}}(r(t), \dot{r}(t)) \right) \\
    &=\sum_{i=0}^n a_i(1-2i) \dot{r}(t)^2 r(t)^{-2i} - \frac{d}{dt}\left(\sum_{i=0}^n 2 a_i \dot{r}(t) r(t)^{1-2i}\right)\\
    &=\sum_{i=0}^n a_i(1-2i) \dot{r}(t)^2 r(t)^{-2i} - 2\sum_{i=0}^n a_i \ddot{r}(t) r(t)^{1-2i} +(1-2i) a_i \dot{r}(t)^2 r(t)^{-2i} \\
    &=\sum_{i=0}^n a_i r(t)^{-2i}\left[(2i-1) \dot{r}(t)^2 - 2r(t) \ddot{r}(t) \right]
\end{align*}
This finally leads to the second order ODE: $\ddot{r}(t) = \frac{\sum_{i=0}^{n} (2i-1) a_i r(t)^{-2i}}{2\sum_{i=0}^{n} a_i r(t)^{1-2i}} \dot{r}(t)^2$.

Similarly, for the scale-invariant metric $\widetilde{G}^n$, we have $\ell_{q(t)} = 2\pi r(t)$ and thus the energy with respect to $r(t)$ writes:
\begin{align*}
    E(r) &= \int_0^1 \sum_{i=0}^n a_i \ell_{q(t)}^{2i-3} \left( \int_{S^1} \langle D_s^i h(t) , D_s^i h(t) \rangle ds \right) dt \\
    &=\int_0^1 \sum_{i=0}^n a_i (2\pi)^{2i-2} \left(\frac{\dot{r}(t)}{r(t)}\right)^2 = \left(\sum_{i=0}^n a_i (2\pi)^{2i-2}\right) \int_0^1 \left(\frac{\dot{r}(t)}{r(t)}\right)^2 dt
\end{align*}
Now, one can easily check that the Euler-Lagrange equations associated to the Lagrangian $L(r,\dot{r}) = (\dot{r}/r)^2$ are exactly $r(t) \ddot{r}(t) = \dot{r}(t)^2$, which, with the boundary conditions $r(0) = r_0$ and $r(1)=r_1$, has the unique solution $r(t) = r_0^{1-t} r_1^t$.

\section{Proof of Theorem \ref{thm:metric_convergence_curve}}
\label{sec:appendix_thm_conv_curve}
To define discrete approximations of a smooth vector field $h$, we first introduce the piecewise constant interpolation operators for $h$ and its derivative on each interval $[\theta_i, \theta_{i+1})$:
\begin{align*}
(I_N^0 h)(\theta) &= h(\theta_i), \\
(I_N^1 h)(\theta) &= \frac{h(\theta_{i+1}) - h(\theta_i)}{\Delta \theta_i}, \\
(\tilde{I}_N^1 h)(\theta) &= \frac{h(\theta_{i}) - h(\theta_{i-1})}{\Delta \theta_{i-1}}.
\end{align*}
Since $h \in C^\infty(S^1, \mathbb{R}^d)$, it is Lipschitz continuous with constant $L_h$. The interpolation error for $I_N^0$ is bounded by
\begin{equation*}
\|I_N^0 h - h\|_{L^\infty(S^1)} \le L_h \cdot \max_i \Delta \theta_i.
\end{equation*}
Therefore,
\begin{equation*}
\|I_N^0 h - h\|_{L^\infty(S^1)} \to 0 \quad \text{as } N \to \infty.
\end{equation*}
Similarly, since $h' \in C^\infty(S^1, \mathbb{R}^d)$, it is Lipschitz continuous with constant $L_{h'}$, yielding
\begin{equation*}
\|I_N^1 h - h'\|_{L^\infty(S^1)} \le L_{h'} \cdot \max_i \Delta \theta_i
\end{equation*}
and
\begin{equation*}
\|\tilde{I}_N^1 h - h'\|_{L^\infty(S^1)} \le L_{h'} \cdot \max_i \Delta \theta_i.
\end{equation*}
Therefore,
\begin{equation*}
\|I_N^1 h - h'\|_{L^\infty(S^1)} \to 0 \quad \text{and} \quad \|\tilde{I}_N^1 h - h'\|_{L^\infty(S^1)} \to 0 \quad \text{as } N \to \infty.
\end{equation*}
To establish the convergence of the discrete first-order arc-length derivative $D_{s,F} h := \frac{I_N^1 h}{|I_N^1 q|}$, recall that the smooth arc-length derivative is given by $D_s h = \frac{h'}{|q'|}$. On each interval $[\theta_i, \theta_{i+1})$, we have $D_{s,F} h(\theta) = \frac{(I_N^1 h)(\theta)}{|(I_N^1 q)(\theta)|}$. Since $q \in \text{Imm}(S^1, \mathbb{R}^d)$ with $|q'(\theta)| \ge c_1 > 0$, and $\|I_N^1 q - q'\|_{L^\infty(S^1)} \to 0$, there exists $N_0 \in \mathbb{N}$ such that for all $N \ge N_0$, $|(I_N^1 q)(\theta)| \ge \frac{c_1}{2}$ uniformly on $S^1$. Using the triangle inequality, we estimate:
\begin{align*}
\|D_{s,F} h - D_s h\|_{L^\infty(S^1)} &= \left\| \frac{I_N^1 h}{|I_N^1 q|} - \frac{h'}{|q'|} \right\|_{L^\infty(S^1)} \\
&\le \left\| \frac{I_N^1 h - h'}{|I_N^1 q|} \right\|_{L^\infty(S^1)} + \left\| h' \left( \frac{1}{|I_N^1 q|} - \frac{1}{|q'|} \right) \right\|_{L^\infty(S^1)} \\
&\le \frac{2}{c_1} \|I_N^1 h - h'\|_{L^\infty(S^1)} + \frac{2 \|h'\|_{L^\infty(S^1)}}{c_1^2} \|I_N^1 q - q'\|_{L^\infty(S^1)}.
\end{align*}
Since $\|I_N^1 h - h'\|_{L^\infty(S^1)} \to 0$ and $\|I_N^1 q - q'\|_{L^\infty(S^1)} \to 0$ as $N \to \infty$, it follows immediately that
\begin{equation*}
\|D_{s,F} h - D_s h\|_{L^\infty(S^1)} \to 0 \quad \text{as } N \to \infty.
\end{equation*}
The discrete second-order derivative operator $(\Delta_{q^N} h)_i$ is constructed via the composition of the discrete primal edge operator $D_{s,F} h$ and the dual vertex operator $D_{s,v} \psi := \frac{\psi_i -\psi_{i-1}}{\vol_{v_i}}$. Specifically, for a discrete vector field $h$ with $h_i = h(\theta_i)$, the discrete Laplacian acting at vertex $v_i$ combines the neighboring edge lengths and differences:
\begin{equation*}
(\Delta_{q^N} h)_i = \frac{1}{\vol_{v_i}} \left( \frac{h_{i+1} - h_i}{|v_{i+1} - v_i|} - \frac{h_i - h_{i-1}}{|v_i - v_{i-1}|} \right),
\end{equation*}
where $\vol_{v_i} = \frac{1}{2}(\vol_{f_{i-1}} + \vol_{f_i}) = \frac{1}{2}(|v_i - v_{i-1}| + |v_{i+1} - v_i|)$ denotes the dual vertex length. Let $\Delta \bar{\theta}_i = \frac{1}{2}(\Delta \theta_{i-1} + \Delta \theta_i)$, and define the piecewise constant function $(I_N^2 h)(\theta) = (\Delta_{q^N} h)_i$ for $\theta \in [\theta_i, \theta_{i+1})$. Rewriting $(\Delta_{q^N} h)_i$ in terms of the parameter increments, we obtain
\begin{equation*}
(\Delta_{q^N} h)_i = \frac{\Delta \bar{\theta}_i}{\vol_{v_i}} \cdot \frac{(D_{s,F} h)(\theta_i) - (D_{s,F} h)(\theta_{i-1})}{\Delta \bar{\theta}_i}.
\end{equation*}
By a Taylor expansion of $h$ and $q$ around $\theta_i$ up to third order, we expand the discrete primal arc-length derivative on $[\theta_i, \theta_{i+1})$ as
\begin{align*}
(D_{s,F} h)(\theta_i) &= \frac{h(\theta_{i+1}) - h(\theta_i)}{|q(\theta_{i+1}) - q(\theta_i)|} \\
&= \frac{h'(\theta_i)\Delta \theta_i + \frac{1}{2}h''(\theta_i)(\Delta \theta_i)^2 + O((\Delta \theta_i)^3)}{|q'(\theta_i)|\Delta \theta_i \left( 1 + \frac{\langle q'(\theta_i), q''(\theta_i) \rangle}{2|q'(\theta_i)|^2} \Delta \theta_i + O((\Delta \theta_i)^2) \right)} \\
&= D_s h(\theta_i) + \frac{1}{2} |q'(\theta_i)| D_s^2 h(\theta_i) \Delta \theta_i + O((\Delta \theta_i)^2),
\end{align*}
where we used the identity $D_s^2 h = \frac{1}{|q'|} \left( \frac{h'}{|q'|} \right)' = \frac{h''}{|q'|^2} - \frac{\langle q', q'' \rangle}{|q'|^4} h'$. Analogously, on $[\theta_{i-1}, \theta_i)$, replacing $\Delta \theta_i$ by $-\Delta \theta_{i-1}$ yields
\begin{equation*}
(D_{s,F} h)(\theta_{i-1}) = D_s h(\theta_i) - \frac{1}{2} |q'(\theta_i)| D_s^2 h(\theta_i) \Delta \theta_{i-1} + O((\Delta \theta_{i-1})^2).
\end{equation*}
Subtracting the two expansions and dividing by $\Delta \bar{\theta}_i = \frac{1}{2}(\Delta \theta_{i-1} + \Delta \theta_i)$, the first-order terms combine cleanly:
\begin{equation*}
\frac{(D_{s,F} h)(\theta_i) - (D_{s,F} h)(\theta_{i-1})}{\Delta \bar{\theta}_i} = |q'(\theta_i)| D_s^2 h(\theta_i) + O\left( \frac{(\Delta \theta_i)^2 + (\Delta \theta_{i-1})^2}{\Delta \theta_{i-1} + \Delta \theta_i} \right).
\end{equation*}
Since $a^2+b^2 \le (a+b)\max(a,b)$ for $a,b>0$,
\begin{equation*}
\frac{(\Delta\theta_{i-1})^2+(\Delta\theta_i)^2}{\Delta\theta_{i-1}+\Delta\theta_i}
\le \max_j \Delta\theta_j,
\end{equation*}
so the remainder is $O(\max_j\Delta\theta_j)$ on any mesh. Moreover, we have:
\begin{align*}
\frac{\vol_{v_i}}{\Delta \bar{\theta}_i} &= \frac{|v_{i+1}-v_i| + |v_{i}-v_{i-1}|}{\Delta \theta_i + \Delta \theta_{i-1}} = \frac{\Delta \theta_i}{\Delta \theta_i + \Delta \theta_{i-1}} \frac{|v_{i+1}-v_i|}{\Delta \theta_i} + \frac{\Delta \theta_{i-1}}{\Delta \theta_i + \Delta \theta_{i-1}} \frac{|v_{i}-v_{i-1}|}{\Delta \theta_{i-1}} \\
&=\frac{\Delta \theta_i}{\Delta \theta_i + \Delta \theta_{i-1}} |(I_N^1 q)(\theta_i)| + \frac{\Delta \theta_{i-1}}{\Delta \theta_i + \Delta \theta_{i-1}} |(\tilde{I}_N^1 q)(\theta_i)|
\end{align*}
Therefore, it follows that for any $i$:
\begin{align*}
&\left| \frac{\vol_{v_i}}{\Delta \bar{\theta}_i} - |q'(\theta_i)| \right| \le \frac{\Delta \theta_i}{\Delta \theta_i + \Delta \theta_{i-1}} |I_N^1 q(\theta_i) - q'(\theta_i)|  + \frac{\Delta \theta_{i-1}}{\Delta \theta_i + \Delta \theta_{i-1}} |\tilde{I}_N^1 q(\theta_i) - q'(\theta_i)| \\
&\le \frac{\Delta \theta_i}{\Delta \theta_i + \Delta \theta_{i-1}} \|I_N^1 q - q'\|_{L^\infty(S^1)} + \frac{\Delta \theta_{i-1}}{\Delta \theta_i + \Delta \theta_{i-1}} \|\tilde{I}_N^1 q - q'\|_{L^\infty(S^1)} \\
&\le \max\{\|I_N^1 q - q'\|_{L^\infty(S^1)},\|\tilde{I}_N^1 q - q'\|_{L^\infty(S^1)}\}
\end{align*}
from which we deduce that $\max_{i} \left| \frac{\vol_{v_i}}{\Delta \bar{\theta}_i} - |q'(\theta_i)| \right| \to 0$ as $N \to \infty$. Combining these estimates with the Lipschitz continuity of $D_s^2 h \in C^\infty(S^1, \mathbb{R}^d)$, we get
\begin{equation*}
\|I_N^2 h - D_s^2 h\|_{L^\infty(S^1)} \to 0 \quad \text{as } N \to \infty.
\end{equation*}
By the exact same arguments, the same estimates hold for the vector field $k$:
\begin{equation*}
\|I_N^0 k - k\|_{L^\infty(S^1)} \to 0, \quad \|D_{s,F} k - D_s k\|_{L^\infty(S^1)} \to 0, \quad \text{and} \quad \|I_N^2 k - D_s^2 k\|_{L^\infty(S^1)} \to 0.
\end{equation*}

Finally, recall that the discrete $H^2$ Sobolev metric $G_{q^N}^2(h, k)$ with weights $a_0, a_1, a_2 \ge 0$ is given by:
\begin{align*}
G_{q^N}^2(h, k) = &a_0 \sum_{i=0}^{N-1} \langle h_i, k_i \rangle \vol_{v_i} + a_1 \sum_{f \in F^N} \langle (D_{s,F} h)_f, (D_{s,F} k)_f \rangle \vol_f \\
&+ a_2 \sum_{i=0}^{N-1} \langle (\Delta_{q^N} h)_i, (\Delta_{q^N} k)_i \rangle \vol_{v_i}.
\end{align*}
This follows from the discrete differential calculus integration by parts formula (see \cite{cerqueira2024sobolev}). Then, using the piecewise constant interpolants and the discrete metric densities $\rho_N^F(\theta) := |(I_N^1 q)(\theta)| = \frac{\vol_{f_i}}{\Delta \theta_i}$ on $[\theta_i, \theta_{i+1})$ and $\rho_N^v(\theta) := \frac{\vol_{v_i}}{\Delta \bar{\theta}_i}$ on $[\theta_{i-1/2}, \theta_{i+1/2})$ (where $\theta_{i+1/2} = \frac{1}{2}(\theta_i + \theta_{i+1})$), each discrete sum can be written as an integral over $S^1$:
\begin{align*}
G_{q^N}^2(h, k) &= a_0 \int_{S^1} \langle \tilde{I}_N^0 h(\theta), \tilde{I}_N^0 k(\theta) \rangle \rho_N^v(\theta) \, d\theta + a_1 \int_{S^1} \langle D_{s,F} h(\theta), D_{s,F} k(\theta) \rangle \rho_N^F(\theta) \, d\theta \\
&\quad + a_2 \int_{S^1} \langle \tilde{I}_N^2 h(\theta), \tilde{I}_N^2 k(\theta) \rangle \rho_N^v(\theta) \, d\theta,
\end{align*}
where $\tilde{I}_N^0 h$ and $\tilde{I}_N^2 h$ denote the piecewise constant interpolants of $h_i$ and $(\Delta_{q^N} h)_i$ on the dual cells $[\theta_{i-1/2}, \theta_{i+1/2})$, which satisfy the same $L^\infty(S^1)$ convergence bounds as $I_N^0 h$ and $I_N^2 h$ since $\max_i (\theta_{i+1/2} - \theta_{i-1/2}) \le \max_i \Delta \theta_i \to 0$. Because both $\rho_N^F \to |q'|$ and $\rho_N^v \to |q'|$ uniformly in $L^\infty(S^1)$ and each interpolant converges uniformly in $L^\infty(S^1)$ to its smooth counterpart, the integrands converge uniformly on the compact domain $S^1$. Passing the limit inside the integrals yields
\begin{align*}
\lim_{N \to \infty} G_{q^N}^2(h, k) &= a_0 \int_{S^1} \langle h(\theta), k(\theta) \rangle |q'(\theta)| \, d\theta + a_1 \int_{S^1} \langle D_s h(\theta), D_s k(\theta) \rangle |q'(\theta)| \, d\theta \\
&\quad + a_2 \int_{S^1} \langle D_s^2 h(\theta), D_s^2 k(\theta) \rangle |q'(\theta)| \, d\theta \\
&= \int_{S^1} \Big( a_0 \langle h, k \rangle + a_1 \langle D_s h, D_s k \rangle + a_2 \langle D_s^2 h, D_s^2 k \rangle \Big) \, ds \\
&= G_q^2(h, k),
\end{align*}
which completes the proof. Lastly, the case of the scale-invariant metric $\widetilde{G}^n_q$ follows in the same way since the discrete total length $\ell_N = \sum_{i=0}^{N-1} \vol_{v_i} = \int_{S^1} \rho_N^v(\theta) \, d\theta$ converges, as $N\rightarrow \infty$, to $\int_{S^1} |q'(\theta)| d\theta = \ell_q$.

\section{Proof of Theorem \ref{thm:metric_convergence_surface}}
\label{sec:appendix_thm_conv_surface}
Let us first consider the case $n=1$. With a slight abuse of notation, we will still write $h$ and $k$ for the vector fields considered on $\Gamma$ instead of the parameter space $S^2$ i.e. for the vector fields $h\circ q^{-1}$ and $k \circ q^{-1}$. Under the above assumptions, the results of \cite{hildebrandt2006convergence} (Theorem 2) give convergence of the area form and of the Laplacian in operator norm. Specifically, the convergence of area form implies that:
    \begin{equation}
    \label{eq:conv_L2_term1}
        \int_{\Gamma^N} \langle h \circ \pi , k\circ \pi \rangle \, d\text{vol}_{\Gamma^N} \xrightarrow[N \rightarrow +\infty]{} \int_{\Gamma} \langle h , k \rangle \, d\text{vol}_{\Gamma}
    \end{equation}
As in the previous proof, let us denote by $I_N^0$ the piecewise constant interpolation operator on $\Gamma^N$: given a function $\psi$ defined on the vertices of $\Gamma^N$, $I^0_N \psi$ is the piecewise constant function on $\Gamma^N$ defined, on each face $f \in F^N$, by $(I^0_N \psi)|_{f} = \frac{1}{3} \sum_{v \in f} \psi_v$. Then we have:
    \begin{equation}
    \label{eq:lump_mass_int}
       \sum_{v \in q^N} \langle h_v,k_v \rangle \text{vol}_v = \int_{\Gamma^N} I_N^0(\langle h, k\rangle) d\text{vol}_{\Gamma^N}.
    \end{equation}
Now, we know that the function $\langle h \circ \pi , k\circ \pi \rangle$ is smooth (and thus has bounded derivatives) on $\Gamma^N$ and coincides with $h$ itself at each of the vertices. Therefore, for each face $f$, $I_N^0(\langle h, k\rangle)$ being the affine interpolant of $\langle h \circ \pi , k\circ \pi \rangle$ on $f$, a classical bound gives that: $\|I_N^0(\langle h, k\rangle) - \langle h , k \rangle \circ \pi\|_{L^\infty} \leq C\, \text{diam}(f)$ where $C$ only depends on the Lipschitz constant of the function $\langle h , k \rangle \circ \pi$. It follows that:
    \begin{align}
        \left|\int_{\Gamma^N} I_N^0(\langle h, k\rangle) d\text{vol}_{\Gamma^N} - \int_{\Gamma^N} \langle h , k \rangle\circ \pi \, d\text{vol}_{\Gamma^N} \right| \leq C\,\text{Vol}(\Gamma^N) \max_{f \in F^N}\{\text{diam}(f)\}
    \end{align}
    which converges to $0$ as $N\rightarrow +\infty$ since the total area $\text{Vol}(\Gamma^N) \rightarrow \text{Vol}(\Gamma)$ (using again Theorem 2 in \cite{hildebrandt2006convergence}) and $\max_{f \in F^N}\{\text{diam}(f)\} \rightarrow 0$ by assumption. Combined with \eqref{eq:conv_L2_term1} and \eqref{eq:lump_mass_int}, it shows that the discrete $0$-th order term of the metric converges to its continuous counterpart.

Focusing now on the first order ($H^1$) term of the metric, the Laplacian operator norm convergence result from \cite{hildebrandt2006convergence} implies that:
    \begin{equation}
    \label{eq:conv_H1_term1}
        \left|\int_{\Gamma} \langle \Delta_{\Gamma^N} h, k \rangle \, d\vol_{\Gamma} - \int_{\Gamma} \langle \Delta_{\Gamma} h , k \rangle d\vol_{\Gamma} \right| \rightarrow 0
    \end{equation}
as $N \rightarrow +\infty$, where $\Delta_{\Gamma^N}$ is the lift of the Laplacian of $\Gamma^N$ to $\Gamma$ which is defined in its weak form by:
    \begin{equation*}
        \int_{\Gamma} \langle \Delta_{\Gamma^N} h, k \rangle \, d\vol_{\Gamma^N} \doteq - \int_{\Gamma^N} \langle \nabla_{\Gamma^N} (h \circ \pi) ,  \nabla_{\Gamma^N} (k \circ \pi) \rangle \, d\vol_{\Gamma^N}.
    \end{equation*}
Let us then consider the  proposed discrete version of the $H^1$ term, which corresponds to the P$^1$ finite element approximation and is equivalent to:
    \begin{equation*}
        \int_{\Gamma^N} \langle \nabla_{\Gamma^N} (I_N^1 h) , \nabla_{\Gamma^N} (I_N^1 k)\rangle \, d\vol_{\Gamma^N}
    \end{equation*}
where $I_N^1 h$ and $I_N^1 k$ are the piecewise linear interpolations of the vector fields $h$ and $k$ evaluated at the vertices of $\Gamma^N$. As follows from the estimates derived in \cite{ciarlet2002finite} (Chapter 3), one has for all $f \in F^N$:
    \begin{equation*}
        \|I_N^1 h - h\circ \pi\|_{1,\infty,f} \leq C(\sigma_{sr}) \|h \circ \pi\|_{2,\infty,f} \, \text{diam}(f)
    \end{equation*}
where $C(\sigma_{sr})$ is a constant only dependent on the shape regularity parameter, and one has a corresponding bound for the vector field $k$. From this, we obtain:
    \begin{align}
    \label{eq:conv_H1_term2}
        &\left|\int_{\Gamma^N} \left(\langle \nabla_{\Gamma^N} (h \circ \pi) ,  \nabla_{\Gamma^N} (k \circ \pi) \rangle - \langle \nabla_{\Gamma^N} (I_N^1 h) , \nabla_{\Gamma^N} (I_N^1 k)\rangle \, d\vol_{\Gamma^N} \right)\right| \nonumber\\
        &\leq C\sum_{f \in F^N} \text{diam}(f) \vol{f}  \nonumber \\
        &\leq C\, \text{Vol}(\Gamma^N) \max_{f \in F^N}\{\text{diam}(f)\}
    \end{align}
where the above $C$ is a constant that only depends on $\sigma$, $\|h\circ\pi\|_{2,\infty}$ and $\|k\circ \pi\|_{2,\infty}$. Thus, this term converges to $0$ as $N\rightarrow+\infty$. Together with \eqref{eq:conv_H1_term1}, this shows that the discrete $H^1$ term in the energy converges to $\int_{\Gamma} \langle \Delta_{\Gamma} h, k \rangle d\vol_{\Gamma} = \int_{S^2} \langle \Delta_{q} h, k \rangle d\vol_q$.

\bibliography{references}
\bibliographystyle{plain}

\end{document}